\documentclass[reqno,11pt]{amsart}
\usepackage{amsmath,amssymb,amsfonts}

\usepackage{extpfeil}

\usepackage{tikz-cd}
\tikzcdset{scale cd/.style={every label/.append style={scale=#1},
        cells={nodes={scale=#1}}}}
\tikzcdset{tikzcd to/.tip={cm to[width=2.5pt,length=4pt]}}

\usepackage{tikz}
\usetikzlibrary{matrix,arrows}
\usepackage{verbatim}
\usepackage[pagebackref,colorlinks,citecolor={red!50!black},linkcolor={blue!80!black}]{hyperref}
\renewcommand*{\backref}[1]{}
\renewcommand*{\backrefalt}[4]{%
	\scriptsize%
	{
		\ifcase #1 (\textcolor{red}{Uncited.})%
		\or (Cited\ on p.~#2)%
		\else (Cited\ on pp.~#2)%
		\fi%
	}%\\[-.6em]
}

\usepackage{orcidlink}

\usepackage{fourier}
\usepackage{inconsolata}
\usepackage[utf8]{inputenc}
\usepackage{microtype}
\title{%Twisted Things\\ or\\
Grothendieck duality over commutative DG-algebras}

\author[L. Alonso]{Leovigildo Alonso Tarr\'{\i}o \orcidlink{0000-0002-6896-0652}}
\address[L. A. T.]{CITMAGA\\
	Department of Mathematics\\
	Universidade de Santiago de Compostela\\
	E-15782  Santiago de Compostela, Spain}
\email{leo.alonso@usc.es}

\author[A. Jerem\'{\i}as]{Ana Jerem\'{\i}as L\'opez \orcidlink{0000-0001-7964-1334}}
\address[A. J. L.]{CITMAGA\\
	Department of Mathematics\\
	Universidade de Santiago de Compostela\\
	E-15782  Santiago de Compostela, Spain}
\email{ana.jeremias@usc.es}

\author[E. Loureiro]{Eduardo Loureiro Novo \orcidlink{0009-0009-6001-1928}}
\address[E. L. N.]{CITMAGA\\
	Department of Mathematics\\
	Universidade de Santiago de Compostela\\
	E-15782  Santiago de Compostela, Spain}
\email{loureironovoe@gmail.com}

\thanks{This work has been partially supported by Xunta de Galicia's ED431C 2023/31 project with E.U.'s FEDER funds.}


\date{unreleased, 
	\emph{typeset}, \today}

\theoremstyle{plain}
\newtheorem{theorem}{Theorem}[section]
\newtheorem{proposition}[theorem]{Proposition}

\newtheorem{lemma}[theorem]{Lemma}
\newtheorem{corollary}[theorem]{Corollary}

\theoremstyle{remark}
\newtheorem{remark}[theorem]{Remark}
\newtheorem*{remark*}{Remark}

\newtheorem{notation}[theorem]{Notation}

\theoremstyle{definition}
\newtheorem{definition}[theorem]{Definition}

\newtheorem{cosa}[theorem]{}			

\numberwithin{equation}{theorem}

\newcommand{\ST}{\boldsymbol{\mathsf{T}}}

\newcommand{\D}{\boldsymbol{\mathsf{D}}}

\newcommand{\LL}{\boldsymbol{\mathsf{L}}}
\newcommand{\R}{\boldsymbol{\mathsf{R}}}

\newcommand{\Du}{\mathcal{D}}
\newcommand{\Rdualizante}{R}
\newcommand{\DGA}{\mathsf{DGA}}

\newcommand{\kos}{\mathsf{Kos}}

\newcommand{\bb}{\mathsf{b}}

\newcommand{\f}{\mathsf{f}}
\newcommand{\cn}{\mathsf{cn}}
\newcommand{\e}{\mathsf{e}}
\newcommand{\ps}{\mathsf{ps}}

\newcommand{\ia}{{\mathfrak a}}

\newcommand{\ip}{{\mathfrak p}}
\newcommand{\iq}{{\mathfrak q}}

\newcommand{\Su}{\mathtt{u}}
\newcommand{\Sd}{\mathtt{d}}
\newcommand{\Sf}{\mathtt{f}}
\newcommand{\Sb}{\mathtt{b}}
\newcommand{\Sl}{\mathtt{l}}
\newcommand{\Sr}{\mathtt{r}}

\newcommand{\lto}{\longrightarrow}
\newcommand{\xto}{\xrightarrow}

\newcommand{\liso}{\mathrel{\tilde{\lto}}}

\DeclareMathOperator{\rhom}{\R{}Hom}

\DeclareMathOperator{\spec}{Spec}

\DeclareMathOperator{\id}{id}

\newcommand{\op}{\mathsf{op}}

\newcommand{\eftf}{\mathsf{eftf}}
\newcommand{\Ho}{\mathrm{H}}

\newcommand{\DGAM}{\mathsf{DGMod}}
\newcommand{\loc}{\mathsf{Loc}}

\DeclareMathOperator{\ssupp}{supp}

\DeclareMathOperator{\fl}{\mathsf{fl}}
\DeclareMathOperator{\cat}{\mathsf{Cat}}

\renewcommand{\Diamond}{{\scriptstyle \Box}}

\newcommand{\ie}{{\it i.e.~}}

\begin{document}
	\begin{abstract}
For a cohomologically noetherian non-positive commutative DG-algebra $A$, the authors studied in \cite{AJLo2} localizing and colocalizing subcategories of $\D(A)$ via supports, obtaining their classification by subsets of $\spec(\Ho^0(A))$. In this paper this is applied to construct, for a flat morphism $f \colon A \to B$ in $\DGA_{\cn}^{\leq 0}$, the exceptional inverse image functor $f^!$ on bounded-below derived categories and prove 
it defines pseudofunctor $(-)^!$, following ideas from \cite{ILN}. In the relative essentially finite-type setting over a Gorenstein base ring, we compare this construction with Shaul's twisted inverse image formalism and establish its compatibility with rigid dualizing complexes.
\end{abstract}
	
\maketitle
\tableofcontents
\section*{Introduction}

	A central result in Algebraic Geometry is Grothendieck duality. In modern abstract terms it establishes the existence and basic properties of the right adjoint of the direct image functor $\R f_*$ for proper morphisms of schemes $f\colon X\to Y$, called  \textit{exceptional inverse image} denoted $f^!$. It is a pseudofunctor (being the adjoint to a pseudofunctor) and its most essential property is flat base change form which it follows several important characterizations (see \cite{H} and \cite{vbc}, as basic references and \cite{yellow} for a detailed modern treatment).
	
	Using Nagata compactification\footnote{See \cite{nag} or \cite{D} for a modern treatment.}, the exceptional inverse image can be extended to the general setting of separated morphisms of finite type between noetherian schemes, preserving its good behavior with respect to flat base change and agreeing with the right adjoint to $\R f_*$ whenever $f$ is proper. To achieve this, one defines the exceptional inverse image pseudofunctor $(-)^!$ using compactification and pasting of pseudofunctors (as explained by Deligne in \cite[Appendix]{H} or, more generally, by Nayak in \cite{nay}). We have to distinguish between two functors associated to a morphism of schemes $f\colon X\to Y$. On one hand, the right adjoint of the direct image functor $\R f_*$, which exists under general assumptions on the morphism $f$, denoted by $f^\times$; and on the other hand, the exceptional inverse image $f^!$. The functor $f^!$ coincides with $f^\times$ if $f$ is proper and with $f^*$ if $f$ is an open immersion.
	
	The lack of an analogous to Nagata compactification prevents to transport this construction to the setting of derived algebraic geometry, specifically to the setting of (connective) commutative differential graded algebras. Fortunately, in \cite{ILN}, there is an alternative viewpoint on the twisted inverse image for separated morphisms of finite type between noetherian schemes. In \cite{ILN} it is defined a canonical transformation between the assignments $(-)^{\times}$ and $(-)^{!}$, that gives an alternative definition for the exceptional inverse image functor for flat, separated, and finite type morphisms between noetherian schemes. 
	
	With this characterization in mind, Khusyairi, in his doctoral thesis \cite{Kh}, advised by Neeman, starts from this definition of the exceptional inverse image functor and develops its main properties, namely, pseudofunctoriality, that in this case is far from being straightforward, and the crucial property of base change. The results of Khusyairi rely on the classification of localizing subcategories on noetherian schemes established in \cite{AJS3}. This classification is a generalization of the classical case for derived categories of noetherian rings in \cite{Nct}. 
	
	Using a method inspired by \cite{Kh}, we define the exceptional inverse image functor  for DG-algebras and show that it satisfies base change (Theorem \ref{cambiobase!x}) and  pseudofunctoriality (Theorem \ref{!pseudofunctor}). To achieve these results, we use in an essential way the classification of localizing subcategories on differential graded algebras established by the authors in \cite{AJLo2}. Pseudofunctoriality will follow from base change. The key point is that the morphisms transformed by $f^\times$ into a isomorphism are the same that those transformed by $f^!$ (Proposition \ref{propiedadanterior}).

	In \cite{S1}, within the context of differential graded algebras, Shaul proposes another construction of the exceptional inverse image functor for commutative differential graded $\mathbb{K}$-algebras that are cohomologically essentially of finite type and have finite flat dimension, where $\mathbb{K}$ is a Gorenstein commutative ring of finite Krull dimension. Shaul's proposal requires the existence of dualizing complexes and is defined only over the subcategories of bounded DG-modules with finitely generated cohomology. We show (Theorem \ref{agree}) that the definition proposed in this work generalizes, for flat morphisms of differential graded algebras, the proposal by Shaul in \cite{S1}, thus giving a generalization of his results.
	
\bigskip

Let us give a brief description of the contents of the paper. In section~1 we recall the basic language on cohomologically noetherian DG-algebras and fixes the categorical framework and notation used throughout. In section~2 we develop the base-change results for the pseudofunctor $(-)^\times$, which provide the technical input needed to transport duality data along flat morphisms. In section~3 we introduce the exceptional inverse image in the DG setting and we present its fundamental properties in the bounded-below context.
	
Building on this construction, in section~\ref{section:CB!} we prove the base-change compatibility formulas for the exceptional inverse image and analyze their functorial behavior. Then we apply these results to obtain the exceptional inverse image pseudofunctor $(-)^!$ and develop its structural compatibilities under composition.
	
Finally, in section~5 we compare our construction with Shaul's twisted inverse image formalism in the presence of dualizing complexes, in the cohomologically essentially finite type setting over a Gorenstein base ring. In particular, it is shown that for flat morphisms both approaches agree and are compatible with the dualizing complex framework.

	%%%%%%%%%%%%%%%%%%%%%%%%%%%%%%%%%%%%%%%%%%%%%%%%%%%%%%%%%%%%%%%%%%%%%%%%%%
\section{Cohomologically noetherian DG-Algebras}
	%%%%%%%%%%%%%%%%%%%%%%%%%%%%%%%%%%%%%%%%%%%%%%%%%%%%%%%%%%%%%%%%%%%%%%%%%%
	Let us start by recalling the basic definitions, following mainly \cite{Y1} and \cite{AJLo2}.
	
\begin{cosa}\textbf{Differential graded rings}.
		A differential graded algebra is a graded algebra $A=\bigoplus_{n\in\mathbb{Z}}A^n$ (over a base ring $\mathbb{K}$, that we will often leave implicit) together with a graded endomorphism $d\colon A\to A$ such that $d \circ d = 0$ and such that the Leibniz rule holds, namely,
\[
	d(ab)=d(a)\cdot b+(-1)^ia\cdot d(b),\quad a\in A^i,\ b\in A^j,\ i,j\in\mathbb{Z}.
\]
In other words $(A,d)$ is a complex such that the algebra structure
\(
	A \otimes A \to A
\)
is a complex homomorphism. We say that $A$ is \emph{non-positive} if $A^i=0$ for all $i>0$. A \emph{homomorphism} of differential graded algebras is a graded ring homomorphism $f\colon A\to B$ that commutes with the differentials, \ie\/ $d_B \circ f = f \circ d_A$. Differential graded algebras and their homomorphisms form a category denoted $\DGA$. The full subcategory of non positive differential graded algebras is denoted $\DGA^{\leq 0}$. Often we will abbreviate \emph{differential graded algebra} as \emph{DG-algebra}.
\end{cosa}

\begin{cosa}
A DG-algebra is \emph{weakly commutative} if $ba=(-1)^{ij}ab$ for all $a\in A^i,\ b\in A^j$. If furthermore $a^2=0$ for all $a\in A^i$ such that $i$ is odd, we say that $A$ is \emph{strongly commutative}. If further $2$ is invertible in $A^0$, every weakly commutative DG-algebra is strongly commutative, so there is a difference only when the characteristic of $A^0$ is 2.
\end{cosa}

\begin{cosa}
 \textbf{Differential graded modules}.
A differential grade module (or DG-module) $M$ over a DG-algebra $A$ is a graded module  with a differential $d_M \colon M\to M$ of degree 1 such that
\[
    d_M(a\cdot m)=d_A(a)\cdot m +(-1)^i a\cdot d_M(m),\ \forall a\in A^i,\ m\in M.
\]
In other words, $M$ is a complex of abelian groups such that the structural map 
\(
A \otimes M \to M
\)
is a homomorphism of complexes. A homomorphism of DG-modules is a homomorphism of complexes that respect the actions of the DG-algebra $A$. We denote by $\DGAM(A)$ the category of DG-modules over $A$ and its homomorphisms.

From $\DGAM(A)$, after passing to the homotopy category and inverting quasi-ismorphisms, we arrive to $\D(A)$, the derived category of differential graded modules. This process is described in \cite[Cap. 7]{Y1}. By $\D^+(A),\ \D^-(A)$ and $\D^{\bb}(A)$ we denote the full triangulated subcategories of $\D(A)$ whose objects are, respectively, DG-modules with cohomology bounded below, bounded above, and bounded.
	
	A DG $A$-module $M$ has \emph{finitely generated cohomology} if $\Ho^n(M)$ is a finitely generated $\Ho^0(A)$-module for every $n\in\mathbb{Z}$.
	We denote by $\D_\f(A)$ the full triangulated subcategory of $\D(A)$ consisting of DG-modules with finitely generated cohomology, and set $\D^\sharp_{\f}(A):= \D^\sharp(A)\cap \D_{\f}(A)$ for each bound condition $\sharp\in \{+,-, \bb\}$.
\end{cosa}

\begin{cosa}\label{cohomologicanoetheriana} 
A non positive, commutative DG-algebra $A$ is said to be \emph{cohomologically noetherian} if $A$ has finite amplitude, $\Ho^0(A)$ is a noetherian ring, and $\Ho^i(A)$ is a finitely generated $\Ho^0(A)$-module for every integer $i<0$. We will work in the setting of commutative, cohomologically noetherian DG-algebras. Let $\DGA_{\cn}^{\leq 0}$ denote the full subcategory of $\DGA^{\leq 0}$ whose objects are commutative, cohomologically noetherian DG-algebras over $\mathbb{K}$. When the base ring must be explicit, we write $\DGA_{\cn|\mathbb{K}}^{\leq 0}$.
\end{cosa}

\begin{cosa}
 Let $f\colon A \to B$ be a homomorphism of DG-algebras. We use as usual a converse convention on super/subscripts with respect to variances to fit with the geometric case.
There is an exact forgetful functor
\[
f_* \colon \D(B) \lto \D(A)
\]
The functor $f_*$ has left and right adjoints defined by
\begin{align*}
    f^{\times}\colon \D(A)&\lto\D(B)& \LL f^*\colon\D(A)&\lto\D(B)\\  
    M&\longmapsto \rhom^\bullet_A(B,M) & M&\longmapsto M\otimes_A^{\LL}   B
\end{align*}
The assignment $(-)_*$ is obviously pseudo-functorial, and it follows that so are $(-)^*$ and $(-)^\times$ (see \cite[(3.6.5)]{yellow}). We will denote the pseudofunctoriality isomorphisms $\ps_*(f,g)$, $\ps^*(f,g)$ and $\ps^{\times}(f,g)$ associated to a composition $g\circ f$ of DG-algebra morphisms for the corresponding pseudofunctors $(-)_*$, $(-)^*$ and $(-)^\times$. When the morphisms involved are clear from context, we will drop the adornments and write $\ps_*$, $\ps^*$ or $\ps^{\times}$ for these pseudofunctoriality isomorphisms, their inverses, or those induced by compositions.
\end{cosa}

	%%%%%%%%%%%%%%%%%%%%%%%%%%%%%%%%%%%%%%%%%%%%%%%%%%%%%%%%%%%%%%%%%%%%%%%%%%
\section{Base change for the \texorpdfstring{$(-)^\times$ pseudofunctor}{TEXT}}
	%%%%%%%%%%%%%%%%%%%%%%%%%%%%%%%%%%%%%%%%%%%%%%%%%%%%%%%%%%%%%%%%%%%%%%%%%%

\begin{cosa}
		A cocartesian square of commutative DG-algebras
		%%%%%%%%%%
		\begin{equation}\label{cuadradocambiobasesuperpor}
			\begin{tikzcd}
				%%%%%%%%%%%%%%%%%%%%%%%%%%%%%%
				A \arrow[r, "f"] \arrow[d, "u"'] & B \arrow[d, "v"]\arrow[dl, phantom, "{\mbox{\scriptsize{$\diamondsuit $}}}"] \\
				%%%%%%%%%%%%%%%%%%%%%%%%%%%%%%
				C \arrow[r, "g"']         & D           
			\end{tikzcd}
		\end{equation}
		%%%%%%%%%%
		in which the morphism $u$ (and hence $v$) is flat,
		there is an associated natural transformation
		$
		\phi_{\mbox{\scriptsize{$\diamondsuit $}}}\colon v^*f^\times \to g^\times u^*,
		$
		of functors defined between the categories $\D(A)$ and $\D(D)$, as we detail below (recall that since $u$ and $v$ are flat morphisms, $\LL u^*=u^*$ and $\LL v^*=v^*$).

		The natural transformation $\xi_{\mbox{\scriptsize{$\diamondsuit $}}}\colon u^*f_*\to g_* v^*$, defined in (\cite[1.14]{AJLo2}), is an isomorphism since $u$ is a flat morphism. Let
		$
		\,\nu_{\mbox{\scriptsize{$\diamondsuit $}}}\colon g_* v^*f^\times \to u^*\,
		$
		be the transformation resulting from the composition
		\[
		g_* v^*f^\times \xto{\,\xi_{\mbox{\tiny{$\diamondsuit $}}}^{-1}f^\times\,}   u^*f_*f^\times \xto{ \,u^*\epsilon_{\times}\,}  u^*,
		\]
		where $\epsilon_\times\colon f_*f^\times \to \id$ is the counit of the adjunction $f_*\dashv f^\times$.

		The adjunction $g_*\dashv g^\times$ provides the base change transformation for the pseudofunctor $(-)^\times$, which will be denoted
\begin{equation}\label{cambiobasesuperpor}
\phi_{\mbox{\scriptsize{$\diamondsuit$}}}\colon v^*f^\times\lto g^\times u^*.
\end{equation}
	It is defined by the composition $v^* f^\times \xto{\,\eta_\times v^* f^\times \,} g^\times g_*  v^* f^\times \xto{\,g^\times\nu_{\mbox{\tiny{$\diamondsuit $}}}\,} g^\times u^*$, where $\eta_\times$ is the unit of the adjunction $g_*\dashv g^\times$.

	\end{cosa}
	
	\begin{cosa}\label{propiedadesfsuperpor} 
		Let us consider the following commutative diagrams in $\DGA_{\cn}^{\leq 0}$.
		%%%%%%%%%%
		\begin{center}
			\begin{tabular}{cc}
				%%%%%%%%%%
				%%%%%%%%%%
				\begin{tikzcd}%[row sep= 5ex, column sep= 6ex]
					%%%%%%%%%%%%%%%%%%%%%%%%%%%%%%
					A
					\arrow[r, "f"]
					\arrow[phantom, rd, "{\mbox{\scriptsize{$\diamondsuit$}}}"]
					\arrow[d, "u"']
					& B
					\arrow[r, "g"]
					\arrow[phantom, dr, "{\mbox{\scriptsize{$\heartsuit $}}}"]
					\arrow[d, "v"]
					& C
					\arrow[d, "w"] \\
					%%%%%%%%%%%%%%%%%%%%%%%%%%%%%%
					A^{\prime}
					\arrow[r, "f^{\prime}"']
					& B^{\prime} \arrow[r, "g^{\prime}"']
					& C^{\prime}      
					%%%%%%%%%%%%%%%%%%%%%%%%%%%%%%
				\end{tikzcd}
				%%%%%%%%%%
				%%%%%%%%%%
				&  \qquad
				%%%%%%%%%%
				%%%%%%%%%%
				\begin{tikzcd}%[row sep= 5ex, column sep= 6ex]
					%%%%%%%%%%%%%%%%%%%%%%%%%%%%%%
					A
					\arrow[r, "f"]
					\arrow[d, "u"']
					\arrow[phantom, rd, "{\mbox{\scriptsize{$\diamondsuit$}}}"]
					& B
					\arrow[d, "v"] \\
					%%%%%%%%%%%%%%%%%%%%%%%%%%%%%%
					A^\prime
					\arrow[r, "f^\prime"]
					\arrow[d, "y"']
					\arrow[phantom, rd, "{\,\mbox{\scriptsize{$\heartsuit^{\prime}$}}}"]
					& B^{\prime} \arrow[d, "z"] \\
					%%%%%%%%%%%%%%%%%%%%%%%%%%%%%%
					A^{\prime\prime}
					\arrow[r, "h"]
					& B^ {\prime\prime}                                  
					%%%%%%%%%%%%%%%%%%%%%%%%%%%%%%
				\end{tikzcd}
				%%%%%%%%%%
				%%%%%%%%%%
			\end{tabular}
		\end{center}
		%%%%%%%%%%
such that the squares $\diamondsuit,\ \heartsuit$, and $\heartsuit^\prime$
are cocartesian and whose vertical morphisms are flat. Concatenating $\diamondsuit$ horizontally with $\heartsuit$ and vertically with $\heartsuit^\prime$ yields the corresponding outer diagrams, which are in turn cocartesian squares.
		%%%%%%%%%%
		\begin{center}
			\begin{tabular}{cc}
				%%%%%%%%%%
				%%%%%%%%%%
				\begin{tikzcd}%[row sep= 6ex, column sep= 6.5ex]
					%%%%%%%%%%%%%%%%%%%%%%%%%%%%%%
					A
					\arrow[r, "gf"]
					\arrow[d, "u"']
					\arrow[phantom, rd, "{\mbox{\scriptsize{$\diamondsuit\heartsuit$}}}"]
					& C \arrow[d, "w"] \\
					%%%%%%%%%%%%%%%%%%%%%%%%%%%%%%
					A^{\prime}
					\arrow[r, "g^{\prime}f^{\prime}"']
					& C^{\prime}      
					%%%%%%%%%%%%%%%%%%%%%%%%%%%%%%
				\end{tikzcd}
				%%%%%%%%%%
				%%%%%%%%%%
				&  \qquad
				%%%%%%%%%%
				%%%%%%%%%%
				\begin{tikzcd}%[row sep= 6ex, column sep= 6.5ex]
					%%%%%%%%%%%%%%%%%%%%%%%%%%%%%%
					A
					\arrow[r, "f"]
					\arrow[d, "yu"']
					\arrow[phantom, rd, "{\mbox{\scriptsize{$\,\begin{array}{c} \diamondsuit^{\phantom{\prime}} \vspace{-0.12 cm}\\ \heartsuit^{\prime}\end{array}$}}}"]
					& B
					\arrow[d, "zv"] \\
					%%%%%%%%%%%%%%%%%%%%%%%%%%%%%%
					A^{\prime\prime}
					\arrow[r, "h"']
					%%%%%%%%%%%%%%%%%%%%%%%%%%%%%%
					& B^{\prime\prime}                                                                   
					%%%%%%%%%%%%%%%%%%%%%%%%%%%%%%
				\end{tikzcd}
				%%%%%%%%%%
				%%%%%%%%%%
			\end{tabular}
		\end{center}
		%%%%%%%%%%

\end{cosa}
	
	\begin{lemma}\label{concatenacionx} 
	The base change transformation $\phi$ is compatible with the horizontal and vertical concatenation of cocartesian squares with flat vertical morphisms, that is, with the previous notation, the following diagrams commute:

		%%%%%%%%%%
		%%%%%%%%%%
		\begin{center}
			\begin{tikzcd}[row sep= 5.5ex, column sep= 7ex]
				%%%%%%%%%%%%%%%%%%%%%%%%%%%%%%
				w^*(gf)^{\times}
				\arrow[rr, "\phi_{\mbox{\tiny{$(\hspace{-0.75pt}\diamondsuit\hspace{-0.75pt}\heartsuit\hspace{-0.5pt})$}}}"]
				\arrow[d, "{\,\,\,\,\,\,w^*\ps^\times}"']
				&
				& (g^{\prime}f^{\prime})^{\times}u^*
				\arrow[d, "{\ps^\times u^*}"] \\
				%%%%%%%%%%%%%%%%%%%%%%%%%%%%%%
				w^*g^{\times}f^{\times}
				\arrow[r, "\phi_{\mbox{\scriptsize{$\heartsuit $}}}f^{\times}"]
				& g^{\prime\times}v^*f^{\times}
				\arrow[r, "g^{\prime\times}\phi_{\mbox{\tiny{$\diamondsuit $}}}"]
				& g^{\prime\times}f^{\prime\times}u^*                   
				%%%%%%%%%%%%%%%%%%%%%%%%%%%%%%
			\end{tikzcd}  
		\end{center}
		%%%%%%%%%%
		
		%%%%%%%%%%
		\vspace{0.05cm}
		%%%%%%%%%%
		%%%%%%%%%%
		\begin{center}
			\begin{tikzcd}[row sep= 5.5ex, column sep= 8ex]
				%%%%%%%%%%%%%%%%%%%%%%%%%%%%%%
				\quad (zv)^*f^{\times}
				\arrow[rr, "\phi_{\mbox{\tiny${\left(\hspace{-0.75pt}{{}^{\diamondsuit}_{\heartsuit^{\prime}}}\hspace{-2pt}\right)}$}}"]
				\arrow[d, "{\ps^*f^\times}"']
				&
				& h^{\times} (yu)^*
				\arrow[d, "{h^\times \ps^*}"] \\
				%%%%%%%%%%%%%%%%%%%%%%%%%%%%%%
				\quad z^*v^* f^{\times}
				\arrow[r, "{z^*}\phi_{\mbox{\scriptsize{$\diamondsuit $}}}"]
				& z^*l^{\times}u^*
				\arrow[r, "\phi_{\mbox{\scriptsize{$\heartsuit^{\prime}$}}}u^*"]
				& h^{\times}y^*u^*                    
				%%%%%%%%%%%%%%%%%%%%%%%%%%%%%%
			\end{tikzcd}
		\end{center}
		%%%%%%%%%%
		%%%%%%%%%%
	\end{lemma}
	
	\begin{proof}
	Let us justify the commutativity of the first diagram, the second is analogous. The transformation $\phi$ is constructed from the natural isomorphism $\xi$ defined for cartesian squares with flat vertical morphisms (according to \cite[1.14]{AJLo2}). Therefore verifying the compatibility of the base change $\phi$ with the concatenation of squares reduces to showing that the natural transformation $\xi$ is compatible with the corresponding concatenation of squares, that is, that the diagram
		
		%%%%%%%%%%
		%%%%%%%%%%
		\begin{equation}\label{cb*concatena}
			\begin{tikzcd}[row sep= 5.5ex, column sep= 6.5ex]
				%%%%%%%%%%
				u^*(gf)_*
				\arrow[d, "u^*{\ps_*}"']
				\arrow[rr, "\xi_{\mbox{\tiny{$(\hspace{-0.75pt}\diamondsuit\hspace{-0.75pt}\heartsuit\hspace{-0.5pt})$}}}"]
				&
				& (g^\prime f^\prime)_*w^* \arrow[d, "{\ps_*}w^*"] \\
				%%%%%%%%%%%%%%%%%%%%%%%%%%%%%%
				u^*f_*g_*
				\arrow[r, "\xi_{\mbox{\tiny{$\diamondsuit $}}}g_*"]
				& f_*^\prime v^*g_*
				\arrow[r, "f^\prime_*\xi_{\mbox{\tiny{$\heartsuit $}}}"]
				& f^\prime_*g_*^\prime w^*                    
				%%%%%%%%%%
			\end{tikzcd}
		\end{equation}
		%%%%%%%%%%
		%%%%%%%%%%
is commutative. To justify the commutativity of (\ref{cb*concatena}) let us consider the  diagram
		%%%%%%%%%%
		%%%%%%%%%%
		\begin{center}
			\begin{tikzcd}[scale cd=0.79, column sep=2.6ex, row sep=5.2ex]
				%%%%%%%%%%
				u^*(gf)_* \arrow[r, "\eta_w"] \arrow[d, "\ps_*"] 
				& u^*(gf)_*w_*w^* \arrow[d, "\ps_*"] \arrow[rr, "\ps_*"]
				&  
				& u^*u_*(g^\prime f^\prime)_*w^* \arrow[r, "\epsilon_u"] \arrow[d, "\ps_*"]
				& (g^\prime f^\prime)_*w^* \arrow[d, "\ps_*"]   \\
				%%%%%%%%%%%%%%%%%%%%%%%%%%%%%%
				u^*f_*g_* \arrow[r, "\eta_w"] \arrow[d, "\eta_v"]
				& u^*f_*g_*w_*w^*  \arrow[r, "\ps_*"] \arrow[d, "\eta_v"]
				& u^*f_*v_*g^\prime_*w^*  \arrow[r, "\ps_*"] \arrow[d, "\eta_v"]\arrow[rd, equal]
				& u^*u_*f^\prime_*g^\prime_*w^* \arrow[r, "\epsilon_u"]
				& f^\prime_*g^\prime_*w^*              \\
				%%%%%%%%%%%%%%%%%%%%%%%%%%%%%%
				u^*f_*v_*v^*g_* \arrow[r, "\eta_w"] \arrow[d, "\ps_*"]
				& u^*f_*v_*v^*g_*w_*w^* \arrow[r,"\ps_*"]\arrow[d,"\ps_*"]
				& u^*f_*v_*v^*v_*g^\prime_*w^*  \arrow[r,"\epsilon_v"]\arrow[d, "\ps_*"]
				& u^*f_*v_*g^\prime_*w^* \arrow[d, "\ps_*"]% \arrow[r, "\ps_*"]
				& %f^\prime_*v^*v_*g^\prime_*w^* \arrow[u, "\epsilon_v"]
				\\
				%%%%%%%%%%%%%%%%%%%%%%%%%%%%%%
				u^*u_*f^\prime_*v^*g_* \arrow[d, "\epsilon_u"]\arrow[r, "\eta_w"]
				& u^*u_*f^\prime_*v^*g_*w_*w^* \arrow[r,"\ps_*"]\arrow[d,"\epsilon_u"]
				& u^*u_*f^\prime_*v^*v_*g^\prime_*w^*\arrow[r, "\epsilon_v"]\arrow[d, "\epsilon_u"]
				& u^*u_*f^\prime_*g^\prime_*w^*\arrow[rd, "\epsilon_u"]
				& %f^\prime_*v^*g_*w_*w^* \arrow[u, "\ps_*"]
				\\
				%%%%%%%%%%%%%%%%%%%%%%%%%%%%%%
				f^\prime_*v^*g_* \arrow[r, "\eta_w"]
				& f^\prime_*v^*g_*w_*w^* \arrow[r,"\ps_*"]
				& f^\prime_*v^*v_*g^{\prime}_*w^* \arrow[rr,"\epsilon_v"] %f^\prime_*v^*g_* \arrow[rr, "\eta_w"]
				& 
				& f^\prime_*g^{\prime}_*w^* \arrow[uuu, equal]
				%%%%%%%%%%                  
			\end{tikzcd}
		\end{center}
		%%%%%%%%%%

		%\vspace{0.25 cm}
		
\noindent where the arrows, as indicated by the labels, are induced either by the units and counits of the adjunctions $(-)^*\dashv (-)_*$, denoted respectively by $\eta$ and $\epsilon$, or by the pseudofunctoriality of $(-)_*$. Using the triangular identity corresponding to the adjunction $v^*\dashv v_*$ and the naturality of the transformations, it is immediate that all the inner squares of the diagram commute; therefore, the outer border, from which we recover (\ref{cb*concatena}), is also commutative.
\end{proof}
	
\begin{cosa}\textbf{The cohomologically finite case.}
			
	The natural transformation $\phi_{\mbox{\scriptsize{$\diamondsuit$}}}$ associated with a square of type (\ref{cuadradocambiobasesuperpor}) may not be an isomorphism in general. There is a natural condition when this holds. To this end, let us introduce the following definition. A morphism $f\colon A\to B$ in $\DGA_{\cn}^{\leq 0}$ is called \emph{cohomologically finite} if $B\in \D_{\f}(A)$, that is, $\Ho^0(B)$ is a finitely generated $\Ho^0(A)$-module.
This extends the notion of \emph{finite} morphism of schemes --- the class of morphisms of schemes that are simultaneously proper and affine. To go beyond that in our context we will need a completely different approach that will be discussed in the next section.
\end{cosa}
	
	We begin with an easy lemma.

\begin{lemma}\label{13124}Let $u\colon A\to C$ be a flat morphism of DG-algebras. Then the canonical morphism
\[
C \otimes_A \rhom^\bullet_A(B,M)\lto\rhom_C(C\otimes_A B ,C\otimes_A M)
\]
is an isomorphism in $\D(C)$, for any $B\in\D_{\f}^-(A)$ and $M\in\D^+(A)$.
\end{lemma}

\begin{proof}
By \cite[Theorem 12.10.14]{Y1}, the derived tensor-evaluation provides an isomorphism in $\D(A)$:
\[
C \otimes_A \rhom^\bullet_A(B,M)\liso \rhom^\bullet_A(B,C \otimes_A M).
\]
Composing with the adjunction isomorphism $u^*\dashv u_*$,
\[
\rhom^\bullet_A(B, C \otimes_A M )\liso \rhom^\bullet_C(C \otimes_A B,C \otimes_A M),
\]
the desired isomorphism is obtained
\[
C \otimes_A \rhom^\bullet_A(B,M)\liso\rhom^\bullet_C(C \otimes_A B,C \otimes_A M).\qedhere
\]
\end{proof}

\begin{theorem}\label{cambiobasedga}
Let $\diamondsuit$ be a cocartesian square in $\DGA^{\leq 0}_{\cn}$
			%%%%%%%%%%
\begin{center}
	\begin{tikzcd}
	A \arrow[r, "f"] \arrow[d, "u"'] & B \arrow[d, "v"]\arrow[dl, phantom, "{\mbox{\scriptsize{$\diamondsuit$}}}"] \\
	C \arrow[r, "g"']                & C\otimes_A B     
	\end{tikzcd}
\end{center}
			%%%%%%%%%%
in which the morphism $u$ is \emph{flat} and the morphism $f\colon A\to B$ is \emph{cohomologically finite}. Then the natural transformation 
\[
\phi_{\mbox{\scriptsize{$\diamondsuit $}}}(M)\colon  v^*f^\times(M)\lto g^\times  u^*(M),
\]
is an isomorphism for any $M\in \D^+(A)$.
\end{theorem}

\begin{proof} Since $B\in\DGA_{\cn}^{\leq 0}$ and the morphism of DG-algebras $f\colon A\to B$ is cohomologically finite, $B$ is a DG-module over $A$ concentrated in non-positive degrees and its cohomologies $\Ho^n(B)$ are finitely generated $\Ho^0(A)$-modules, that is, $B\in\D_{\f}^-(A)$. Under these hypotheses, the canonical homomorphism established in Lemma~\ref{13124}, 
\begin{equation}
C \otimes_A \rhom^\bullet_A(B,M) \lto \rhom^\bullet_C(C \otimes_A B ,C \otimes_A M) \label{ladoizquierdo},
\end{equation}
is an isomorphism for any $M\in\D^+(A)$. Consequently, the homomorphism
\[
g_*\phi_{\mbox{\scriptsize{$\diamondsuit $}}}(M)\colon g_* v^* f^\times(M)\lto g_*g^\times u^*(M)
\]
is an isomorphism in $\D(C)$, since it arises from the composition
\begin{align*}
g_* v^* f^\times(M)& = g_*((C\otimes_AB) \otimes_B \rhom^\bullet_A(B,M))\\
				   & \cong C \otimes_A \rhom^\bullet_A(B,M) \\
				   & \cong \rhom^\bullet_C(C \otimes_A B, C\otimes_A M)  \tag{\ref{ladoizquierdo}}\\
				   & = g_*g^\times u^*(M),
\end{align*}
where the unlabeled identifications follow from the fact that $u$ and $v$ are flat morphisms. From the conservative nature of the forgetful functor $g_*$, it  follows that $\phi_{\mbox{\scriptsize{$\diamondsuit $}}}(M)$ is an isomorphism as wanted.
\end{proof}

		%%%%%%%%%%%%%%%%%%%%%%%%%%%%%%%%%%%%%%%%%%%%%%%%%%%%%%%%%%%%%%%%%%%%%%%%%%
\section{Exceptional inverse image in DG-Algebras}\label{admirable}
		%%%%%%%%%%%%%%%%%%%%%%%%%%%%%%%%%%%%%%%%%%%%%%%%%%%%%%%%%%%%%%%%%%%%%%%%%%
	
In this section we construct the exceptional inverse-image pseudofunctor $(-)^!$ in the DG-context, following the idea in the setting of noetherian schemes given in \cite{ILN} for flat morphisms. 

\begin{cosa}\textbf{The exceptional inverse image functor}.
A morphism of DG-algebras $f\colon A\to B$ has an associated commutative diagram
\[
	\begin{tikzcd}
		A
		\arrow[r, "f"] \arrow[d, "f"']
		\arrow[rd, phantom, "{\mbox{\scriptsize{$\diamondsuit$}}}"]
		& B \arrow[d, "\pi_2"] \arrow[rdd, "\id_B", bend left]
		& \\
        B
		\arrow[r, "\pi_1"]
		\arrow[rrd, "\id_B"', bend right]
		& B\otimes_AB \arrow[rd, "\delta"]
		& \\
		&
		& B
	\end{tikzcd}\label{cambiobase!x-diag}
\]
where $\pi_1=\id_B\otimes_A f$ and $\pi_2=f\otimes \id_B$ are the canonical projections that complete the cocartesian square $\diamondsuit$ and $\delta\colon B\otimes_AB\to B$ is the algebra morphism given by multiplication (determined by the commutativity of the diagram).	

We define the \emph{exceptional inverse image functor} associated to a morphism of DG-algebras $f\colon A \to B$,
\[
f^!\colon \D(A)\to\D(B),
\]
as the composition 
\begin{equation}\label{DGdefinition!}
	f^!:={\LL}\delta^*\pi_1^\times \LL f^*
\end{equation}
	
		%\begin{notation}
	Given a morphism of DG-algebras $f \colon A\to B$, we denote $B\otimes_A B$ by $B_A^\e$, or simply $B^\e$ when the base $A$ is clear. With this notation, we have the following  explicit characterization
		%\end{notation}

	\[
	f^!(-):=B \otimes_{B_A^{\e}}^{\LL} \rhom^\bullet_B(B_A^{\e},B\otimes_A^{\LL}  -),
	\]
	which, by the adjunction $\otimes^{\LL} - \rhom^\bullet$, can be further rewritten as 
	\[
	f^!(-)=B \otimes_{B_A^{\e}}^{\LL}  \rhom^\bullet_A(B,B\otimes_A^{\LL} -).
	\]
\end{cosa}		
	
\begin{cosa}\textbf{A natural transformation}.
		If $f$ is a flat morphism in $\DGA_{\cn}^{\leq 0}$, relating the functors $f^\times$ and $f^!$, there is a natural transformation 
		\[\psi(f)\colon f^\times\lto f^!,\]
defined as the composition
\begin{center}
	\begin{tikzcd}[column sep = 2.5ex]
		f^\times \arrow[r, equal] \arrow[rrrrrdd, "\psi(f)"', dashed]
		& \id_B^* f^\times \arrow[rrrr, "\ps^*f^\times"]
		& & & & \LL\delta^*\pi_2^*f^\times 
		\arrow[dd, "\LL\delta^*\phi_{\mbox{\scriptsize{$\diamondsuit $}}}"] \\
		& & & & & \\
		& & & & &\LL\delta^*\pi_1^\times f^*    
	\end{tikzcd}
\end{center}
where $\phi_{\mbox{\scriptsize{$\diamondsuit $}}}$ is the natural base-change transformation associated with the DG-algebra diagram (see (\ref{cambiobasesuperpor}))
\begin{center}
	\begin{tikzcd}
		A \arrow[r, "f"]  \arrow[d, "f"'] & B \arrow[d, "\pi_2"] 
		\arrow[dl, phantom, "{\mbox{\scriptsize{$\diamondsuit$}}}"] \\
		B \arrow[r, "\pi_1"]              & B\otimes_AB   
	\end{tikzcd}
\end{center}

\end{cosa}

	\begin{proposition}\label{cambiodebasex}
		Let $f\colon A\to B$ be a cohomologically finite and flat morphism in $\DGA_{\cn}^{\leq 0}$. Then the natural transformation
		\[
		\psi(f)\colon f^\times\lto f^!,
		\]
		defines an isomorphism between the functors $f^\times\colon \D^+(A)\to\D^+(B)$ and $f^!\colon \D^+(A)\to\D^+(B)$.
	\end{proposition}
	\begin{proof}
		If $f$ is flat and cohomologically finite, then by Theorem~\ref{cambiobasedga}, $\phi_{\mbox{\scriptsize{$\diamondsuit $}}}$ is an isomorphism. By pseudofunctoriality $\ps^* f^\times $ is an isomorphism,
		therefore $\psi(f)$ is also an isomorphism.
	\end{proof}

\begin{remark} Our next task is to explore the basic properties of this construction. Specifically we aim to establish in Section~\ref{section:CB!} base change and the pseudofunctoriality of $(-)^!$ for flat morphisms. To achieve this background results, we will need to invoke the classification of localizing subcategories in categories of DG-modules established in \cite{AJLo2}. 

One of the main tools for proving that the assignment $(-)^!$ is pseudofunctorial is the use of \emph{Koszul complexes}.
\end{remark}
	
\begin{cosa}\textbf{Koszul Complexes}.\label{complexeskoszul}
Given a commutative ring $S$ and a collection of elements $s_1,\ldots,s_n\in S$, the associated Koszul complex is the complex of $S$-modules
\[
	\kos(S;s_1,\ldots,s_n):=\kos(S;s_1)\otimes\cdots\otimes\kos(S;s_n)
\]
where, for each $i\in \{1,\ldots,n\}$, $\kos(S;s_i)$ is the complex given by
\[
	\cdots\lto 0\lto S\stackrel{\cdot s_i}\lto S\lto 0\lto\cdots
\]
concentrated in degrees $-1$ and $0$.
		
		Now let $A$ be a commutative DG-algebra and $r\colon A\to \Ho^0(A)$ the canonical morphism. For a family of elements $a_1,\ldots,a_n\in A^0$, the Koszul complex associated with $({a_1},\ldots,{a_n})$ over $A$ is the complex
		\[
		\kos(A;{a_1},\ldots,{a_n}):=\kos(A^0;{a_1},\ldots,{a_n})\otimes_{A^0}A.
		\]
		From the definition, it is immediate that
		\[
		r^*(\kos(A;{a_1},\ldots,{a_n}))\cong \kos(\Ho^0(A);r(a_1),\ldots,r(a_n)).
		\]
When the family $a_1,\ldots,a_n\in A^0$ is fixed, we write $K_A:=\kos(A;{a_1},\ldots,{a_n})$ for convenience. Then $r^*K_A$ is the corresponding Koszul complex over $\Ho^0(A)$, namely $\kos(\Ho^0(A);r(a_1),\ldots,r(a_n))$.
		
		Notice that Koszul complexes are \emph{perfect} complexes, so they belong to the smallest thick subcategory of $\D(A)$ generated by $A$. Therefore, for any $M\in\D(A)$,
		\[
		\rhom^\bullet_A(K_A,M)\cong K_A^\vee\otimes_A^{\LL}M.
		\]
		where $K_A^\vee:=\rhom^\bullet_A(K_A,A)$ is the dual complex of $K_A$. Moreover, $K_A$ is self-dual up to shift, i.e., $K_A^\vee\cong K_A[-n]$.
\end{cosa}

\begin{cosa}\textbf{Supports}.	
Let $A\in \DGA^{\leq 0}_{\cn}$. Given $\ip\in\spec(\Ho^0(A))$ a prime ideal in the underlying ring, denote $j_{\ip}\colon\Ho^0(A)\to k(\ip)$  the canonical homomorphism to the residue field $k(\ip)$. We will further denote by $i_{\ip}\colon A \to k(\ip)$ the composition $j_{\ip} \circ r$. Recall from \cite[3.3]{AJLo2} the following notion. For a DG-module $M\in\D(A)$, the set
\[
\ssupp_A(M):=\{\ip\in\spec(\Ho^0(A))\ |\ i_{\ip*}k(\ip)\otimes_{A}^{\LL} M\neq 0\},
\]
is called the \emph{support of $M$}.
		
As before, let $K_A$ be the Koszul complex associated with the $n$-tuple $(a_1,\ldots,a_n)$ of degree-zero elements of $A$, then, by \cite[Lemma 5.8]{AJLo2},
		\[
		\ssupp_A(K_A)=\ssupp_{\Ho^0(A)}(\LL r^*K_A)=Z,
		\]
		where $Z\subset \spec(\Ho^0(A))$ is the closed subset determined by the ideal $\langle r(a_1),\ldots, r(a_n)\rangle$,
		\(
		Z=\{\iq\in\spec(\Ho^0(A))\ |\ \langle r(a_1),\ldots, r(a_n) \rangle \subset\iq\}.
		\)
In fact, since $\Ho^0(A)$ is a noetherian ring, any fixed closed subset $Z\subset\spec(\Ho^0(A))$ can be realized as the support of a suitable Koszul complex over $A$.

In the next results we will need the following notation from \cite[4.2]{AJLo2}. We denote by $\loc(S)$ the smallest localizing subcategory of a triangulated category $\ST$ that contains a set of objects $S\subset\ST$. We will call $\loc(S)$  the localizing subcategory of $\ST$ \emph{generated} by $S$. If $S = \{M\}$ for $M \in \ST$ then we use $\loc(M) = \loc(\{M\})$.
\end{cosa}

\begin{proposition}\label{propiedadanterior} Let $A\in \DGA^{\leq 0}_{\cn}$, and let $M\in\D(A)$ be a DG-module such that $W:=\ssupp_A(M)$ is a specialization-closed subset of\/ $\spec(\Ho^0(A))$. Then:
\begin{itemize}
	\item[$(1)$]For $N\in\D(A)$, $M\otimes^{\LL}_A N=0$ if and only if\/ $\rhom^\bullet_A(M,N)=0$.
	\item[$(2)$]If $\varphi\colon N_1\to N_2$ is a morphism in $\D(A)$, then $M\otimes^{\LL}_A \varphi$ is an isomorphism if and only if\/ $\rhom^\bullet_A(M,\varphi)$ is an isomorphism.
\end{itemize}
\end{proposition}

\begin{proof}
		Statement (2) is an immediate consequence of (1), taking $N$ to be the third vertex of a triangle in $\D(A)$ with base map $\varphi$:
		\[
		N_1\stackrel{\varphi}\lto N_2\lto N\stackrel{+}\lto.
		\]
		To prove (1), choose a family of closed subsets $\{W_i\}_{i\in I}$ in $\spec(\Ho^0(A))$ such that $W=\cup_{i\in I}W_i$.
As explained in \ref{complexeskoszul}, since $\Ho^0(A)$ is a noetherian ring, for each closed subset we can choose $W_i\subset \spec(\Ho^0(A))$ a Koszul complex $K_i$ over $A$ such that $\ssupp_A(K_i)=W_i$. Moreover, by the self-duality property of Koszul complexes, 
the dual complex $K_i^{\vee}=\rhom^\bullet_A(K_i,A)$ is also a perfect complex such that $\ssupp_{A}(K_i^\vee)=W_i$. By \cite[Corollary 5.7]{AJLo2}, we get 
\[
	\loc_A(M)=\loc_A(\{K_i\}_{i\in I})=\loc_A(\{K_i^\vee\}_{i\in I}).
\]
The claim in (1) follows from the chain of equivalences:
\begin{align*}
	M\otimes_A^{\LL}N=0& \Longleftrightarrow K_i\otimes_A^{\LL} N=0,\ \forall i\in I\\
	&\Longleftrightarrow K_i^\vee\otimes_A^{\LL} N=0,\ \forall i\in I\\
	&\Longleftrightarrow\rhom^\bullet_A(K_i,N)=0,\ \forall i\in I\\
	&\Longleftrightarrow  \rhom^\bullet_A(M,N)=0.  \qedhere
\end{align*}
\end{proof}
	
\begin{corollary} \label{sobreiso}
		Let $f\colon A\to B$ be a surjective morphism of DG-algebras in $\DGA_{\cn}^{\leq 0}$ and $\varphi\colon N_1\to N_2$ a morphism in $\D(A)$. Then the following are equivalent
		\begin{enumerate}
	\item[$(a)$]
	the morphism $f^\times\varphi$  is an isomorphism in $\D (B)$;
	\item[$(b)$]
	the morphism $\LL f^*\varphi$  is an isomorphism in $\D(B)$.
		\end{enumerate}
\end{corollary}

\begin{proof}
		Observe that $\ssupp_A(f_*B)$ is a closed subset of $\spec(\Ho^0(A))$ defined by the ideal $\ia=\ker (\Ho^0(f))$. Let $M=f_*B$ and, as in (1) of the previous proposition,  $N$ denotes the third vertex of a triangle in $\D(A)$ with base map $\varphi$,
		\[
		N_1\stackrel{\varphi}\lto N_2\lto N\stackrel{+}\lto.
		\]
		Proving the stated result is equivalent to proving that $f^\times N=0$ if and only if, $f^* N=0$, for every $N\in \D(A)$. That this equivalence holds is an immediate consequence of part (1) of the previous proposition. Indeed, the result follows from the following chain of equivalences 
		%\[
\begin{align*}
	f^\times N=0 \Longleftrightarrow f_*  f^\times N=0
	&\Longleftrightarrow \rhom^\bullet_A(f_*B,N)=0 \\
	&\Longleftrightarrow f_*B \otimes_A  N=0 \\
	&\Longleftrightarrow f_*(B \otimes_B \LL f^* N)=0 \\
	&\Longleftrightarrow f_*(\LL f^* N)=0 \Longleftrightarrow \LL f^* N=0, 		\end{align*}
		%\]
 given by conservative property of $f_*$, the adjunction isomorphism $f_* \dashv f^\times$, property~\ref{propiedadanterior}, and the projection formula.
		%\qedhere
\end{proof}
	
	From the previous statements we deduce the following results, which we will use repeatedly throughout the rest of this paper.
	%%%%%
	%%%%%
	\begin{lemma}\label{lemaprevio1}
		Consider, in $\DGA_{\cn}^{\leq0}$, the diagram of cocartesian squares of algebras whose vertical morphisms $u$, $v$, and $w$ are flat:
		\begin{center}
	\begin{tikzcd}
		A \arrow[r, "f"] \arrow[d, "u"'] \arrow[rd, "{\mbox{\scriptsize{$\diamondsuit$}}}", phantom] & B \arrow[r, "g"] \arrow[d, "v"] \arrow[rd, "{\mbox{\scriptsize{$\heartsuit$}}}", phantom] & C \arrow[d, "w"] \\
		A^\prime \arrow[r, "f^\prime"']                                     & B^\prime \arrow[r, "g^\prime"']                                      & C^\prime        
	\end{tikzcd}
		\end{center}
		If $g\circ f\colon A \to C$ is a cohomologically finite morphism, then for every $M\in\D^+(A)$, the natural map
		\[
		g^{\prime\times}\phi_{\mbox{\scriptsize{$\diamondsuit $}}}(M)\colon  g^{\prime\times}v^*f^\times(M)\lto  g^{\prime\times}f^{\prime\times}u^*(M)
		\]
		is an isomorphism in $\D(C')$.
	\end{lemma}
	
	\begin{proof}
		If $gf$ is cohomologically finite, then $g$ is cohomologically finite as well. Therefore, by Theorem~\ref{cambiobasedga}, the homomorphisms
		\[
		\begin{aligned}
	\phi_{\mbox{\scriptsize{$\diamondsuit\heartsuit$}}}(M) &\colon w^*(gf)^\times (M) \lto (g^\prime f^\prime)^\times u^*(M), \\
	\phi_{\mbox{\scriptsize{$\heartsuit $}}}(N)&\colon w^*g^\times (N) \lto g^{\prime \times} v^*(N)
		\end{aligned}
		\]
		are isomorphisms in $\D^+(C^\prime)$, for all $M\in\D^+(A)$ and $N\in\D^+(B)$. As a consequence of Lemma~\ref{concatenacionx}, using pseudofunctoriality isomorphisms for $(-)^\times$, we get $\phi_{\diamondsuit\heartsuit}(M)$ as the composition:
		\begin{align*}
	w^*(gf)^\times(M)\liso w^*g^\times f^\times(M) &\xto[]{\phi_{\mbox{\tiny{$\heartsuit $}}}f^\times} g^{\prime\times} v^*f^\times(M) \\
	&\xto[]{g^{\prime\times}\phi_{\mbox{\tiny{$\diamondsuit $}}} }g^{\prime\times}f^{\prime\times}u^*(M)\liso (g^\prime f^\prime)^\times u^* (M)
		\end{align*}
		and since $\phi_{\mbox{\scriptsize{$\diamondsuit\heartsuit$}}}(M)$ and $\phi_{\mbox{\scriptsize{$\heartsuit $}}}f^\times(M)$ are isomorphisms, it follows that $ g^{\prime\times}\phi_{\mbox{\scriptsize{$\diamondsuit $}}}(M)$ is also an isomorphism.
	\end{proof}
	%%%%%
	%%%%%
	\begin{proposition}\label{lemaprevio2}
		Let $f\colon A\to B$ and $g\colon B\to C$ be morphisms in $\DGA_{\cn}^{\leq 0}$ such that $g$ is surjective, $f$ is flat, and $gf$ is cohomologically finite. Then the canonical homomorphisms
		\begin{itemize}
	\item[$(1)$] $\LL g^*\psi(f)(M)\colon \LL g^*f^\times(M)\lto \LL g^*f^!(M)$,
	\item[$(2)$] $g^\times\psi(f)(M)\colon g^\times f^\times(M)\to g^\times f^!(M)$
		\end{itemize}
		are isomorphisms for every $M\in\D^+(A)$.
	\end{proposition}
	
	\begin{proof}
		Consider the following diagram in $\DGA_{\cn}^{\leq 0}$, where $\heartsuit$ and $\diamondsuit$ are cocartesian squares:
		%%%%%%%%%%
		%%%%%%%%%%
		\begin{center}
	\begin{tikzcd}
		%%%%%%%%%%%%%%%%%%%%%%%%%%%%%%
		A
		\arrow[r, "f"]
		\arrow[rd, "{\mbox{\scriptsize{$\heartsuit$}}}", phantom]
		\arrow[d, "f"']
		& B
		\arrow[r, "g"]
		\arrow[d, "\pi_2"']
		\arrow[rd, "{\mbox{\scriptsize{$\diamondsuit$}}}", phantom]
		& C
		\arrow[d, "p_2"]
		&    \\
		%%%%%%%%%%%%%%%%%%%%%%%%%%%%%%
		B
		\arrow[r, "\pi_1"]
		& B\otimes_A B
		\arrow[r, "p_1"]
		\arrow[u, "\delta"', bend right=49]
		& B\otimes_A B\otimes_B C
		\arrow[r, "\bar{\delta}"]
		& C
		%%%%%%%%%%%%%%%%%%%%%%%%%%%%%%
	\end{tikzcd}
		\end{center}
		%%%%%%%%%%
		%%%%%%%%%%
		As in the case of $\pi_1$ and $\pi_2$, the morphisms $p_1$ and $p_2$ denote the canonical projections. Here $\bar{\delta}\colon B\otimes_A B\otimes_BC\to B\otimes_BC\cong C$ corresponds to the morphism $\delta\otimes_B\id_C$, where $\delta\colon B_A^e\to B$ is multiplication. It is straightforward to check that $g\delta=\bar{\delta} p_1$. By pseudofunctoriality of $\ps^\times$, we obtain canonical isomorphisms between $g^\times\delta^\times$ and $\bar{\delta}^\times p_1^\times$.
		
		Since $g$ is cohomologically finite, $\phi_{\mbox{\scriptsize{$\diamondsuit $}}}(N)$ is an isomorphism for every $N\in\D^+(B)$, and the previous lemma ensures that $p_1^\times\phi_{\mbox{\scriptsize{$\heartsuit $}}}(M)$ is also an isomorphism for each $M\in\D^+(A)$. The composition
		{\small
	\[
	g^\times \delta^\times \pi_2^* f^\times(M)\liso \bar{\delta}^\times p_1^\times\pi_2^* f^\times (M)\xto{\,\,\bar{\delta}^\times p_1^\times\phi_{\mbox{\tiny{$\heartsuit $}}}\,\,}\bar{\delta}^\times p_1^\times\pi_1^\times f^*(M)\liso g^\times \delta^\times\pi_1^\times f^*(M),
	\]
		}%
		is precisely $g^\times \delta^\times\phi_{\mbox{\tiny{$\heartsuit $}}}(M)$, which is an isomorphism; therefore Corollary~\ref{sobreiso} guarantees that the composed homomorphism
		\[
		\LL g^*f^\times(M)\liso  \LL g^* \LL \delta^*\pi_2^*f^\times (M)\xto{\,\,\LL g^* \LL \delta^*\phi_{\mbox{\tiny{$\heartsuit $}}}\,\,}  \LL g^* \LL\delta^*\pi_1^\times f^*(M)\liso  \LL g^*f^!(M)
		\]
		is also an isomorphism, proving (1). Moreover, since $g$ is surjective, applying Corollary~\ref{sobreiso} again to this last morphism we conclude that (2) is an isomorphism.
	\end{proof}
	
	%%%%%%%%%%%%%%%%%%%%%%%%%%%%%%%%%%%%%%%%%%%%%%%%%%%%%%%%%%%%%%%%%%%%%%%%%%
\section{Flat base change and pseudofunctoriality}\label{section:CB!}

	%%%%%%%%%%%%%%%%%%%%%%%%%%%%%%%%%%%%%%%%%%%%%%%%%%%%%%%%%%%%%%%%%%%%%%%%%%
	
	In (\ref{cambiobasesuperpor}) we defined the base-change transformation associated with the pseudofunctor $(-)^\times$. We now use it to define the base change \emph{isomorphism} for the exceptional inverse image.
	
	\begin{cosa}\label{defcambiobase!}
		Consider a cocartesian square of flat morphisms in $\DGA_{\cn}^{\leq 0}$:
		%%%%%%%%%%
		%%%%%%%%%%
		\begin{equation*}%\label{otrocdb}
	\begin{tikzcd}
		%%%%%%%%%%%%%%%%%%%%%%%%%%%%%%
		A \arrow[r, "f"] \arrow[d, "u"'] \arrow[rd, "{\mbox{\scriptsize{$\diamondsuit$}}}" description, phantom] & B \arrow[d, "v"]   \\
		%%%%%%%%%%%%%%%%%%%%%%%%%%%%%%
		C \arrow[r, "g"']                                                       &  D%B\otimes_AC
		%%%%%%%%%%%%%%%%%%%%%%%%%%%%%%
	\end{tikzcd}
		\end{equation*}
		%%%%%%%%%%
		%%%%%%%%%%
		Using canonical projections and multiplication morphisms, we can expand $\diamondsuit$ into the following diagram of cocartesian squares:
		%%%%%%%%%%
		%%%%%%%%%%
		\begin{equation}\label{diagranacambiobase!}
	\begin{tikzcd}
		%%%%%%%%%%%%%%%%%%%%%%%%%%%%%%
		A
		\arrow[r, "f"]
		\arrow[rd, "{\mbox{\scriptsize{$\diamondsuit$}}}" description, phantom]
		\arrow[d, "u"']
		& B
		\arrow[r, "\pi_1"]
		\arrow[rd, "{\mbox{\scriptsize{$\heartsuit$}}}" description, phantom]
		\arrow[d, "v"']
		& [1.25em] B\otimes_A   B
		\arrow[r, "\delta"]
		\arrow[d, "p"]
		& B \arrow[d, "v"] \\
		%%%%%%%%%%%%%%%%%%%%%%%%%%%%%%
		C
		\arrow[r, "g"']
		& D
		\arrow[r, "\pi_1^\prime"']
		& D \otimes_C D
		\arrow[r, "\delta^\prime"']
		& D   
		%%%%%%%%%%%%%%%%%%%%%%%%%%%%%%
	\end{tikzcd}   
		\end{equation}
		%%%%%%%%%%
		%%%%%%%%%%
		
		The \emph{natural base-change transformation} for the exceptional inverse image associated with the diagram $\diamondsuit$, denoted
		\[
		\theta_{\mbox{\scriptsize$\diamondsuit$}}\colon v^*f^!\lto g^!u^*, 
		\]
is defined by the composition
		\[
		\begin{aligned}
	v^*f^! = v^* \LL \delta^*\pi_1^\times f^* & \xrightarrow{ \,\,\,\,\, \ps^* \pi_1^\times f^* \,\,\,\, }    \LL\delta^{\prime *}p^*\pi_1^\times f^*  \\
	& \xrightarrow{ \,\,\LL\delta^{\prime *}\phi_{\mbox{\tiny{$\heartsuit $}}}f^*\,\,} \LL\delta^{\prime *}\pi_1^{\prime\times}v^* f^*\\
	& \xrightarrow{ \,\,\, \LL\delta^{\prime *}\pi_1^{\prime \times} \ps^* \,\,\, }  \LL\delta^{\prime *}\pi_1^{\prime \times}g^*u^* = g^!u^*,
		\end{aligned}
		\]
		where the first and third morphisms are the isomorphisms given by pseudofunctoriality of $\ps^*$.
	\end{cosa}
	\begin{notation}\label{cuborubik}
		Given a diagram $\,\Box\,$ with the shape
		%%%%%%%%%%%%%%%
		{\small
	\[
	%%%%%%%%%%%%%%%
	\begin{tikzcd}
		%%%%%%%%%%%%%%%
		& \bullet \arrow[dd] \arrow[rr]  &                                             & \bullet \arrow[dd]  \\
		%%%%%%%%%%%%%%%%%%%%%%%%%%%%%%
		\bullet \arrow[dd] \arrow[rr, crossing over]\arrow[ur]
		&                                & \bullet \arrow[dd, crossing over]\arrow[ur] &  \\
		%%%%%%%%%%%%%%%%%%%%%%%%%%%%%%
		& \bullet  \arrow[rr]            &                    & \bullet             \\
		%%%%%%%%%%%%%%%%%%%%%%%%%%%%%%
		\bullet \arrow[rr] \arrow[ur]
		&                                & \bullet \arrow[from=uu, crossing over]  \arrow[ur]    &                              
		%%%%%%%%%%%%%%%%%%%%%%%%%%%%%%
	\end{tikzcd}
	%%%%%%%%%%%%%%%
	\]
		}%
		%%%%%%%%%%%%%%%
		\noindent we refer to the subdiagrams determined by each face, using the notation $\,\Box_{\Su}\,$ for the top face, $\,\Box_{\Sd}\,$ for the bottom face, $\,\Box_{\Sl}\,$ for the left face, and $\,\Box_{\Sr}\,$ for the right face, $\,\Box_{\Sf}\,$ for the front face and $\,\Box_{\Sb}\,$ for the back face.
	\end{notation}

	\begin{theorem}[\textbf{Inverse Images and Base Change}] \label{cambiobase!x}
		Consider in $\DGA_{\cn}^{\leq 0}$ a cocartesian square with all morphisms flat
		%%%%%%%%%%
		\begin{center}
	\begin{tikzcd}%[column sep ={6em,between origins}, row sep=3em]
		%%%%%%%%%%%%%%%%%%%%%%%%%%%%%%
		A
		\arrow[r, "f"]
		\arrow[d, "u"']
		\arrow[rd, "{\mbox{\scriptsize{$\diamondsuit$}}}" description, phantom]
		& B \arrow[d, "v"]   \\
		%%%%%%%%%%%%%%%%%%%%%%%%%%%%%%
		C \arrow[r, "g"] &  D
		%%%%%%%%%%%%%%%%%%%%%%%%%%%%%%
	\end{tikzcd}
		\end{center}
		%%%%%%%%%%
		Then the natural transformation
		\[
		\theta_{\mbox{\scriptsize$\diamondsuit$}}\colon v^*f^!\to g^!u^*,
		\]
		between the functors $v^*f^!\colon\D^+(A)\to\D^+(D)$ and $g^!u^*\colon\D^+(A)\to\D^+(D)$ is an isomorphism.
		Moreover, the transformation $\theta_{\mbox{\scriptsize$\diamondsuit$}}$ is compatible with the base-change transformation of the pseudofunctor $(-)^\times$, i.e., the diagram
		%%%%%%%%%%
		\begin{equation}\label{cambiobase1}
	\begin{tikzcd}[column sep =4em, row sep=3em]
		%%%%%%%%%%%%%%%%%%%%%%%%%%%%%%
		v^*f^\times \arrow[r, "\phi_{\mbox{\tiny{$\diamondsuit $}}}"] \arrow[d, "v^*\psi(f)"']
		& g^\times u^* \arrow[d, "\psi(g)u^*"] \\
		%%%%%%%%%%%%%%%%%%%%%%%%%%%%%%
		v^*f^! \arrow[r, "\theta_{\mbox{\tiny$\diamondsuit$}}"]
		& g^!u^*                              
		%%%%%%%%%%%%%%%%%%%%%%%%%%%%%%
	\end{tikzcd}        
		\end{equation}
		%%%%%%%%%%
		is commutative.
	\end{theorem}
	
	\begin{proof}
		We begin by proving commutativity of diagram (\ref{cambiobase1}). To this end,
		with the notation established in (\ref{diagranacambiobase!}), consider the commutative diagram
		%%%%%%%%%%
		%%%%%%%%%%
		{\small
			\begin{equation} \label{cambiobase!2}
				\begin{tikzcd}
					%%%%%%%%%%%%%%%%%%%%%%%%%%%%%%
					& B\arrow[rr,"\pi_1"]\arrow[dd,"v"',near end]
					&
					& B\otimes_A B \arrow[dd, "p"] \arrow[rr, "\delta"]
					&
					& B \arrow[dd, "v"] \\
					%%%%%%%%%%%%%%%%%%%%%%%%%%%%%%
					A \arrow[ru,"f"]\arrow[rr, "\qquad f", crossing over] \arrow[dd, "u"']
					&
					& B \arrow[ru,"\pi_2"] 
					&
					&                   \\
					%%%%%%%%%%%%%%%%%%%%%%%%%%%%%%
					& D \arrow[rr,"\pi_1^\prime",near start] &
					& D\otimes_C D \arrow[rr,"\delta^\prime"]       
					&
					& D      \\
					%%%%%%%%%%%%%%%%%%%%%%%%%%%%%%
					C \arrow[rr,"g"]\arrow[ru, "g"]
					&
					& D\arrow[ru,"\pi_2^{\prime}"]\arrow[from=uu,"v",near start,crossing over]
					&
					&                  
					%%%%%%%%%%%%%%%%%%%%%%%%%%%%%%
				\end{tikzcd}
			\end{equation}               
		}%
		%%%%%%%%%%
		%%%%%%%%%%
		We use this diagram to rewrite the definition of the base-change homomorphism from \ref{defcambiobase!} in terms of the natural base-change transformation $\phi$. Denoting by $\Diamond$ the cube on the left, the face $\Diamond_{\Sf}$ is exactly the diagram $\diamondsuit$ in the statement, and the face $\Diamond_{\Sb}$ is the square $\heartsuit$ in (\ref{diagranacambiobase!}).
		
		With the morphisms of diagram (\ref{cambiobase!2}) in mind, we build the following diagram 
		of functors and natural transformations from those appearing in diagram (\ref{cambiobase1}):
		
		%%%%%%%%%%%%%%%
		\begin{equation}\label{subdiagramas1}
			\begin{tikzcd}[column sep =6.5ex, row sep=3em]
				%%%%%%%%%%%%%%%%%%%%%%%%%%%%%%
				v^*f^\times \arrow[r, "v^*{\ps^*}f^\times"]\arrow[ddd, "{\phi_{\mbox{\scriptsize$\Diamond_{\Sf}$}}}"', bend right=10, dashed] 
				& [2em] v^*\LL\delta^* \pi_2^* f^\times \arrow[r, " v^*\LL\delta^*\phi_{\mbox{\scriptsize$\Diamond_{\Su}$}}"] \arrow[d, "\ps^* \pi_2^* f^\times"']
				& [2em] v^*\LL\delta^* \pi_1^\times f^* \arrow[r, equal] \arrow[d, "\ps^* \pi_1^\times f^*"]
				& v^*f^! \arrow[ddd, "\theta_{\mbox{\scriptsize$\Diamond_{\Sl}$}}", bend left=10, dashed] \\
				%%%%%%%%%%%%%%%%%%%%%%%%%%%%%%
				& \LL\delta^{\prime *}p^* \pi_2^* f^\times \arrow[d, "\LL\delta^{\prime *} \ps^* f^\times"'] \arrow[r, "\LL\delta^{\prime *}p^*\phi_{\mbox{\scriptsize$\Diamond_{\Su}$}}"]
				& \LL\delta^{\prime *}p^* \pi_1^\times f^* \arrow[d, "\LL\delta^{\prime*}\phi_{\mbox{\scriptsize$\Diamond_{\Sb}$}}f^*"]
				&    \\
				%%%%%%%%%%%%%%%%%%%%%%%%%%%%%%
				& \LL\delta^{\prime *}\pi_2^{\prime *} v^* f^\times \arrow[d, "\LL\delta^{\prime*} \pi_2^{\prime *}\phi_{\mbox{\scriptsize$\Diamond_{\Sf}$}}"']
				& \LL\delta^{\prime *}\pi_1^{\prime\times} v^* f^* \arrow[d, "\ps^* \LL\delta^{\prime *}\pi_1^{\prime\times}"]
				&   \\
				%%%%%%%%%%%%%%%%%%%%%%%%%%%%%%
				g^\times u^* \arrow[r, "{\ps^*}g^\times u^*"']
				& {\LL\delta^{\prime *}\pi_2^{\prime *} g^{\times} u^*} \arrow[r, "{\LL\delta^{\prime*}\phi_{\mbox{\scriptsize$\Diamond_{\Sd}$}}u^*}"']
				& \LL\delta^{\prime *}\pi_1^{\prime\times} g^* u^* \arrow[r, equal]
				& g^!u^*                                                       
				%%%%%%%%%%%%%%%
			\end{tikzcd}
		\end{equation}
		%%%%%%%%%%%%%%%     
		
		The fact that (\ref{cambiobase1}) is a commutative diagram follows from commutativity of each subdiagram in (\ref{subdiagramas1}). The side rectangles are trivially commutative. The left rectangle is commutative by the pseudofunctoriality isomorphism $\ps^*$ and the right one by definition of the transformation $\theta_{\mbox{\scriptsize$\Diamond_{\Sl}$}}$ from the transformation $\phi_{\mbox{\scriptsize$\Diamond_{\Sb}$}}$ (see \ref{defcambiobase!}, with $\Diamond_{\Sl}=\diamondsuit$ and $\Diamond_{\Sb}=\heartsuit$).
			By naturality of the pseudofunctoriality isomorphism $\ps^*$, the upper central square is also commutative. Finally, commutativity of the lower central square follows from compatibility of the base-change transformation $\phi$ with vertical concatenation of cocartesian squares (Lemma~\ref{concatenacionx}), since vertically concatenating the differential graded algebra diagrams $\Diamond_{\Sf}$ and $\Diamond_{\Sd}$ yields the same diagram as concatenating $\Diamond_{\Su}$ and $\Diamond_{\Sb}$.

		To prove that, for every DG-module $M\in\D^+(A)$, the morphism $\theta_{\mbox{\scriptsize$\diamondsuit$}}(M)\colon v^*f^!(M)\to g^!u^*(M)$ is an isomorphism in $\D^+(D)$, we focus on the back face of diagram (\ref{cambiobase!2}), namely:
		%%%%%%%%%%
		\[
		\begin{tikzcd}[column sep =4.5em, row sep=3em]
			%%%%%%%%%%%%%%%%%%%%%%%%%%%%%%
			B \arrow[r, "\pi_1"] \arrow[d, "v"'] \arrow[rd, "{\mbox{\scriptsize{$\Diamond_{\Sb}$}}}", phantom]
			& B\otimes_A B \arrow[r, "\delta"] \arrow[d, "p"]   
			& B \arrow[d, "v"] \\
			%%%%%%%%%%%%%%%%%%%%%%%%%%%%%%
			D \arrow[r, "\pi^\prime_1"]
			& D\otimes_C D \arrow[r, "\delta^\prime"]
			& D
			%%%%%%%%%%%%%%%%%%%%%%%%%%%%%%  
		\end{tikzcd}
		\]
		%%%%%%%%%%
		%%%%%%%%%%
		
		\noindent Since the composition $\delta\pi_1$ is the identity, it is in particular a cohomologically finite morphism, and we can apply Lemma~\ref{lemaprevio1} to deduce that $\delta^{\prime\times}\phi_{\mbox{\scriptsize$\Diamond_{\Sb}$}}(N)$ is an isomorphism in $\D^+(D)$ for every $N\in \D^+(B)$. Moreover, since $\delta^{\prime}$ is surjective, by Corollary~\ref{sobreiso},  $\delta^{\prime *}\phi_{\mbox{\scriptsize$\Diamond_{\Sb}$}}(N)$ is also an isomorphism in $\D^+(D)$. Using that the morphism $f$ is flat, for $M\in\D^+(A)$ we have $N=f^*M\in \D^+(B)$. From commutativity of the right side subdiagram of (\ref{subdiagramas1}) we conclude that the natural morphism $\theta_{\mbox{\scriptsize$\diamondsuit$}}(M)$ is an isomorphism for every $M\in \D^+(A)$.\qedhere
\end{proof}
	
	%%%%%%%%%%%%%%%%%%%%%%%%%%%%%%%%%%%%%%%%%%%%%%%%%%%%%%%%%%%%%%%%%%%%%%%%%%
%\section{The Exceptional Inverse Image Pseudofunctor}\label{section:ps!}
	%%%%%%%%%%%%%%%%%%%%%%%%%%%%%%%%%%%%%%%%%%%%%%%%%%%%%%%%%%%%%%%%%%%%%%%%%%
	
	\begin{cosa}%[Pseudofunctoriality Isomorphism]
		\label{defps!}
		Given composable morphisms $A\stackrel{f}\to B\stackrel{g}\to C$ in $\DGA_{\cn}^{\leq 0}$, consider the following diagram of cocartesian squares:
		
		%%%%%%%%%%
		%%%%%%%%%%
		\begin{equation}\label{diagramacomposicion1}
			\begin{tikzcd}[column sep =4em, row sep=2.5em]
				%%%%%%%%%%
				A \arrow[r, "f"] \arrow[d, "gf"'] \arrow[rd, "{\mbox{\scriptsize{$\diamondsuit$}}}", phantom]
				& B \arrow[r, "g"] \arrow[d, "p_2"] \arrow[rd, "{\mbox{\scriptsize{$\heartsuit$}}}", phantom]
				& C \arrow[d, "q_2"]
				&   \\
				%%%%%%%%%%%%%%%%%%%%%%%%%%%%%%
				C \arrow[r, "p_1"] \arrow[rr, "q_1"', bend right=2em]
				& C\otimes_A B \arrow[r, "q"]
				& C\otimes_A C \arrow[r, "\delta"]
				& C
				%%%%%%%%%%%%%%%%%%%%%%%%%%%%%%
			\end{tikzcd}
		\end{equation}
		%%%%%%%%%%
		%%%%%%%%%%
		which is a decomposition of the diagram
		%%%%%%%%%%
		%%%%%%%%%%
		\[
		\begin{tikzcd}%[column sep =4em, row sep=2.5em]
			%%%%%%%%%%%%%%%%%%%%%%%%%%%%%%
			A \arrow[r, "g\circ f"] \arrow[d, "g\circ f"']
			& C \arrow[d, "q_2"]               &   \\
			%%%%%%%%%%%%%%%%%%%%%%%%%%%%%%
			C \arrow[r, "q_1"]
			& C\otimes_A C \arrow[r, "\delta"] & C  
			%%%%%%%%%%%%%%%%%%%%%%%%%%%%%%
		\end{tikzcd}
		\]
		%%%%%%%%%%
		%%%%%%%%%%
		where $q_1$, $q_2$, $p_1$, and $p_2$ are the projections indicated by the subscripts.
		
		Suppose that $f$ and $g$, and therefore $gf$, are flat. Then, between the functors $(gf)^!\colon \D^+(A)\lto \D^+(C)$ and $g^!f^!\colon \D^+(A)\lto \D^+(C)$ we define the natural transformation
		\[
		\rho(f,g)\colon(gf)^!\lto g^!f^!,
		\]
		given by the following composition
		%%%%%begin{align}%%%%%
		\begin{align}
			(gf)^!:=\LL\delta^*q_1^\times (gf)^*
			&\xto[\phantom{\LL\delta^*q^\times\psi(p_1)(gf)^*}]{\LL\delta^* \ps^\times (gf)^*}  \LL\delta^*q^\times p_1^\times (gf)^* \notag \\
			&\xrightarrow[\phantom{\LL\delta^*q^\times\psi(p_1)(gf)^*}]{\LL\delta^*q^\times\psi(p_1)(gf)^*} \LL\delta^*q^\times p_1^!(gf)^* \label{ec1}\\
			&\xrightarrow[\phantom{\LL\delta^*q^\times\psi(p_1)(gf)^*}]{\LL\delta^*\psi(q)p_1^!(gf)^*}\LL\delta^*q^!p_1^!(gf)^* \label{ec2}\\
			&\xrightarrow[\phantom{\LL\delta^*q^\times\psi(p_1)(gf)^*}]{\LL\delta^*q^!\theta_{\mbox{\tiny$\diamondsuit$}}^{-1}} \LL\delta^*q^!p_2^*f^! \notag \\
			&\xrightarrow[\phantom{\LL\delta^*q^\times\psi(p_1)(gf)^*}]{\LL\delta^*\theta_{\mbox{\tiny$\heartsuit$}}^{-1}f^!}  \LL\delta^*q_2^*g^!f^!\xto{\,\,\,\ps^*g^!f^!\,\,\,} g^!f^! \notag
		\end{align}
		%%%%%%end{align}%%%%%
	\end{cosa}
	\begin{proposition} \label{pseudo!}
		The natural transformation $\rho(f,g)$, defined between the functors $(gf)^!\colon \D^+(A)\lto \D^+(C)$ and $g^!f^!\colon \D^+(A)\lto \D^+(C)$, is an isomorphism.
	\end{proposition}
	\begin{proof}
		As seen in the extended definition of $\rho$, it is enough to prove that transformations (\ref{ec1}) and (\ref{ec2}) are isomorphisms for every $N\in \D^{+}(A)$.
		
		For the first transformation, note that $\delta qp_1=\id_C$, in particular, $\delta q$ is a surjective morphism. By Proposition~\ref{lemaprevio2} (2), for the DG-module $M:=(gf)^* N\in \D^+(C)$, the homomorphism $(\delta q)^\times p_1^\times M \xto{\text{via }\psi(p_1)} (\delta q)^\times p_1^!M$ is an isomorphism, that is, $\delta^\times q^\times p_1^\times M \xto{\text{via }\psi(p_1)} \delta^\times q^\times p_1^!M$ is an isomorphism. On the other hand, $\delta$ is also surjective, and consequently Corollary~\ref{sobreiso} guarantees that $\LL \delta^*q^\times p_1^\times M\xto{\,\,\LL\delta^*q^\times \psi(p_1)(M)\,\,} \LL\delta^*q^\times p_1^! M$ is also an isomorphism.
		
For the second transformation, by (1) of Proposition~\ref{lemaprevio2}, we have that
\[
\LL\delta^*q^\times L \xto{\,\,\,\LL\delta^*\psi(q)\,\,\,} \LL\delta^*q^! L
\]
is an isomorphism in $\D^+(C)$, where $L:=p_1^!(gf)^* N\in \D^+(C\otimes_A B)$.
\end{proof}
	
	Next we prove that the transformation $\rho(-,-)$ is compatible with the pseudofunctoriality of $(-)^\times$.
	\begin{proposition}\label{AyudaCubo}
		For any pair of flat morphisms $A\stackrel{f}\to B\stackrel{g}\to C$ in $\DGA_{\cn}^{\leq 0}$, the diagram 
		%%%%%%%%%%
		\begin{equation}\label{diagramacomposicion2}
			\begin{tikzcd}[column sep =4em, row sep=3em]
				%%%%%%%%%%%%%%%%%%%%%%%%%%%%%%
				(gf)^\times \arrow[r, "{\ps^\times(f,g)}"] \arrow[d, "\psi(gf)"'] & g^\times f^\times \arrow[d, "\psi(g)\psi(f)"] \\
				%%%%%%%%%%%%%%%%%%%%%%%%%%%%%%
				(gf)^! \arrow[r, "{\rho(f,g)}"]                                   & g^! f^!                                      
				%%%%%%%%%%%%%%%%%%%%%%%%%%%%%%
			\end{tikzcd}
		\end{equation}
		%%%%%%%%%%
		is commutative.
	\end{proposition}
	
	\begin{proof}
		With the notation in (\ref{diagramacomposicion1}), consider the following expansion of diagram (\ref{diagramacomposicion2}):
		%%%%%%%%%%
		%%%%%%%%%%
		\begin{center} 
			\begin{tikzcd}[scale cd=0.77, column sep=9ex]
				%%%%%%%%%%%%%%%%%%%%%%%%%%%%%%%%  
				(gf)^\times \arrow[r, "{\ps^\times}"] \arrow[dd, "{\ps^*}(gf)^\times"]\arrow[rdd, "{\small{\mbox{$(1)$}}}", phantom]  
				& g^\times f^\times \arrow[dd, "{\ps^*g^\times f^\times}"] \arrow[rr, "\psi(g)\psi(f)"] \arrow[rrdd, "{\small{\mbox{$(2)$}}}", phantom]
				& 
				& g^!f^! \arrow[dd, "{\ps^*g^\times f^\times}"'] \\
				%%%%%%%%%%%%%%%%%%%%%%%%%%%%%%
				&&&\\
				%%%%%%%%%%%%%%%%%%%%%%%%%%%%%% 
				\LL\delta^* q_2^* (gf)^\times \arrow[dddd, "\LL\delta^*\phi(\diamondsuit\heartsuit)"] \arrow[r, "{\LL\delta^*q_2^*\ps^\times}"] \arrow[rdddd, "{\small{\mbox{$(3)$}}}", phantom]
				& \LL\delta^* q_2^*g^\times f^\times \arrow[dd, "\LL\delta^*\phi_{\mbox{\scriptsize{$\heartsuit $}}}f^\times"'] \arrow[r, "\LL\delta^*q_2^*\psi(g)f^\times"] \arrow[rdd, "{\small{\mbox{$(4)$}}}", phantom]
				& \LL\delta^*q_2^*g^! f^\times \arrow[r, "\LL\delta^*q_2^* g^!\psi(f)"] \arrow[dd, "\LL\delta^*\theta(\heartsuit)f^\times"] \arrow[rdd, "{\small{\mbox{$(5)$}}}", phantom]
				& \LL\delta^*q_2^* g^! f^! \arrow[dd, "\LL\delta^*\theta(\heartsuit)f^!"']    \\
				%%%%%%%%%%%%%%%%%%%%%%%%%%%%%%
				&&&\\
				%%%%%%%%%%%%%%%%%%%%%%%%%%%%%%
				& \LL\delta^*q^\times p_2^*f^\times \arrow[dd, "\LL\delta^*q^\times\phi_{\mbox{\scriptsize{$\diamondsuit $}}}"'] \arrow[r,"\LL\delta^*\psi(q)p_2^*f^\times"] \arrow[rdd, "{\small{\mbox{$(6)$}}}", phantom]
				& \LL\delta^* q^!p_2^*f^\times \arrow[r, "\LL\delta^*q^!p_2^*\psi(f)"] \arrow[dd, "\LL\delta^*q^!\phi_{\mbox{\scriptsize{$\diamondsuit $}}}"] \arrow[rdd, "{\small{\mbox{$(7)$}}}", phantom]
				& \LL\delta^*q^! p_2^* f^! \arrow[dd, "\LL\delta^*q^!\theta_{\mbox{\scriptsize$\diamondsuit$}}"'] \\
				%%%%%%%%%%%%%%%%%%%%%%%%%%%%%%
				&&&\\
				%%%%%%%%%%%%%%%%%%%%%%%%%%%%%%
				
				\LL\delta^*q_1^\times(gf)^* \arrow[d, equal] \arrow[r, "{\LL\delta^*{\ps^\times}(gf)^*}"']
				& \LL\delta^*q^\times p_1^\times(gf)^*  \arrow[r, "\LL\delta^*\psi(q)p_1^\times(gf)^*"] %\arrow[d, "\simeq"]
				& \LL\delta^* q^!p_1^\times (gf)^* \arrow[r, "\LL\delta^*q^!\psi(p_1)(gf)^*"']
				& \LL\delta^*q^!p_1^!(gf)^*  \\
				%%%%%%%%%%%%%%%%%%%%%%%%%%%%%%
				(gf)^!                 &   &   & 
				%%%%%%%%%%%%%%%%%%%%%%%%%%%%%%                                           
			\end{tikzcd}
		\end{center}
		%%%%%%%%%%
		%%%%%%%%%%
		Note that commutativity of the outer border of this diagram implies commutativity of (\ref{diagramacomposicion2}), since the composition of the morphisms in the left column is, by definition, $\psi(gf)$, and the composition of the morphisms in the bottom row with the inverses of the morphisms in the right column is $\rho(f,g)$. Therefore, proving commutativity of subdiagrams (1)--(7) is enough to prove commutativity of the diagram in the statement.
		
		Commutativity of squares (1) and (2) follows from the pseudofunctoriality of $\ps^*$. Lemma~\ref{concatenacionx} guarantees that base change $\phi$ is compatible with horizontal concatenation of squares, and consequently (3) is commutative.
		
		Squares (4) and (7) are commutative thanks to the compatibility of the base changes $\theta$ and $\phi$, as established by Theorem~\ref{cambiobase!x}.

		Finally, diagram (5) commutes as a consequence of the naturality of $\theta_{\mbox{\scriptsize{$\heartsuit$}}}$ and $\psi(f)$, and similarly commutativity of (6) follows from the naturality of the transformations $\phi_{\mbox{\scriptsize{$\heartsuit $}}}$ and $\psi(g)$.\qedhere

	\end{proof}
	
	The following two propositions establish for $(-)^!$ properties analogous to those established in Lemma~\ref{concatenacionx} for base change of the pseudofunctor $(-)^\times$; that is, the base change $\theta$ is compatible with vertical and horizontal concatenation of squares.
	\begin{proposition} \label{f!vertical} Consider, in $\DGA_{\cn}^{\leq 0}$, the following commutative diagram of flat morphisms
		%%%%%%%%%%
		\begin{equation}\label{concatenarvertivalcambiodebase!}
			\begin{tikzcd}[column sep =3em, row sep=2em]
				%%%%%%%%%%%%%%%%%%%%%%%%%%%%%%
				A \arrow[r, "f"] \arrow[d, "u"'] \arrow[rd, "{\mbox{\scriptsize{$\diamondsuit$}}}", phantom] & A^\prime \arrow[d, "u^\prime"] \\
				%%%%%%%%%%%%%%%%%%%%%%%%%%%%%%
				B \arrow[r, "g"] \arrow[d, "v"'] \arrow[rd, "{\mbox{\scriptsize{$\heartsuit$}}}", phantom]   & B^\prime \arrow[d, "v^\prime"] \\
				%%%%%%%%%%%%%%%%%%%%%%%%%%%%%%
				C \arrow[r, "h"]                                                     & C^\prime
				%%%%%%%%%%%%%%%%%%%%%%%%%%%%%%                    
			\end{tikzcd}
		\end{equation}
		%%%%%%%%%%
		\noindent such that squares $\diamondsuit$ and $\heartsuit$
		are cocartesian. Then the following diagram is commutative:
		%%%%%%%%%%
		\begin{equation}\label{resultadoconcatenarvertivalcambiodebase!}
			\begin{tikzcd}[column sep =4em, row sep=3em]
				%%%%%%%%%%
				(v^\prime u^\prime)^*f^! \arrow[rr, "\theta_{\mbox{\tiny${\left(\hspace{-0.75pt}{{}^{\diamondsuit}_{\heartsuit}}\hspace{-1.5pt}\right)}$}}"] \arrow[d, "\ps^*"']
				&  
				& h^!(vu)^* \arrow[d, "\ps^*"] \\
				%%%%%%%%%%%%%%%%%%%%%%%%%%%%%%
				v^{\prime *} u^{\prime *} f^! \arrow[r, "v^{\prime *}\theta_{\mbox{\tiny$\diamondsuit$}}"]
				& v^{\prime *} g^! u^ * \arrow[r, "\theta_{\mbox{\tiny$\heartsuit$}}u^*"]
				& h^! v^* u^*                  
				%%%%%%%%%%
			\end{tikzcd}
		\end{equation}
		%%%%%%%%%%
%when applied to a complex in $\D^+(C')$.
	\end{proposition}

	\begin{proof}
		Let us expand diagram (\ref{concatenarvertivalcambiodebase!}) to obtain the following diagram, whose outer border is still the square $\binom{\diamondsuit}{\heartsuit}$,
		%%%%%%%%%%
		\begin{center}
			\begin{tikzcd}[column sep =3.5em, row sep=2.5em]
				%%%%%%%%%%%%%%%%%%%%%%%%%%%%%%
				A \arrow[r, "f"]
				\arrow[d, "u"']
				\arrow[rd, "{\mbox{\scriptsize{$\diamondsuit$}}}", phantom]
				& A^\prime
				\arrow[r, "\pi_1"] \arrow[d, "u^\prime"]
				\arrow[rd, "{\mbox{\scriptsize{$\diamondsuit^\prime$}}}", phantom]
				& A^\prime\otimes_AA^\prime
				\arrow[r, "\delta_1"]
				\arrow[d, "u^{\prime\prime}"]
				& A^\prime
				\arrow[d, "u^\prime"] \\
				%%%%%%%%%%%%%%%%%%%%%%%%%%%%%%
				B \arrow[r, "g"]
				\arrow[d, "v"']
				\arrow[rd, "{\mbox{\scriptsize{$\heartsuit$}}}", phantom]
				& B^\prime
				\arrow[r, "\pi_2"]
				\arrow[d, "v^\prime"]
				\arrow[rd, "{\mbox{\scriptsize{$\heartsuit^\prime$}}}", phantom]
				& B^\prime\otimes_BB^\prime
				\arrow[r, "\delta_2"]
				\arrow[d, "v^{\prime\prime}"]
				& B^\prime
				\arrow[d, "v^\prime"] \\
				%%%%%%%%%%%%%%%%%%%%%%%%%%%%%%
				C \arrow[r, "h"]
				& C^\prime
				\arrow[r, "\pi_3"]
				& C^\prime\otimes_CC^\prime
				\arrow[r, "\delta_3"]
				& C^\prime                      
				%%%%%%%%%%%%%%%%%%%%%%%%%%%%%%
			\end{tikzcd}
		\end{center}
		%%%%%%%%%% 
		With the notation of this diagram in mind, we can expand diagram (\ref{resultadoconcatenarvertivalcambiodebase!}) as follows:
		%%%%%%%%%%
		\begin{center}     
			\begin{tikzcd}[scale cd=0.7, column sep=8.2ex, row sep=4ex]
				%%%%%%%%%%%%%%%%%%%%%%%%%%%%%%
				(v^\prime u^\prime)^*f^!
				\arrow[d, equal]
				\arrow[rrr, "\theta_{\mbox{\tiny${\left(\hspace{-0.75pt}{{}^{\diamondsuit}_{\heartsuit}}\hspace{-1.5pt}\right)}$}}"]
				\arrow[rrrd, "{\mbox{\scriptsize{$(1)$}}}", phantom]
				&
				& 
				& h^!(vu)^* \arrow[d, equal] \\
				%%%%%%%%%%%%%%%%%%%%%%%%%%%%%%
				(v^\prime u^\prime)^*\LL\delta_1^*\pi_1^\times f^*
				\arrow[dd, "\ps^*\pi_1^\times f^*"']
				\arrow[r, "\ps^*\pi_1^\times f^*"]
				\arrow[rdddd, "{\mbox{\scriptsize{$(2)$}}}",phantom]
				& \LL\delta_3^*(v^{\prime\prime} u^{\prime\prime})^*\pi_1^\times f^*
				\arrow[r, "\LL\delta_3^*\phi_{\mbox{\tiny${\left(\hspace{-0.75pt}{{}^{\diamondsuit^{\prime}}_{\heartsuit^{\prime}}}\hspace{-1pt}\right)}$}}f^*"']
				& \LL\delta_3^*\pi_3^\times(v^{\prime} u^{\prime})^*f^*
				\arrow[r, "\LL\delta_3^*\pi_3^\times\ps^*"]                                     
				& \LL\delta_3^*\pi_3^\times h^*(vu)^*
				\arrow[dd, "\LL\delta_3^*\pi_3^\times\ps^*"]  \\
				%%%%%%%%%%%%%%%%%%%%%%%%%%%%%%
				\\
				%%%%%%%%%%%%%%%%%%%%%%%%%%%%%%
				v^{\prime *} u^{\prime *}\LL\delta_1^*\pi_1^\times f^*
				\arrow[dd, "v^{\prime *}\ps^*\pi_1^\times f^*"']
				& v^{\prime *} \LL\delta_2^*\pi_2^\times g^*u^{*}
				\arrow[r, "\ps^*\pi_2^\times g^*u^{*}"]
				\arrow[rdd, "{\mbox{\scriptsize{$(3)$}}}", phantom]
				& \LL\delta_3^* v^{\prime\prime *}\pi_2^\times g^*u^*
				\arrow[r, "\LL\delta_3^*\phi_{\mbox{\tiny$\heartsuit^\prime$}}g^* u^*"]
				\arrow[dd, "\ps^*\pi_2^\times g^*u^{*}"]
				& \LL\delta_3^*\pi_3^\times  v^{\prime *}g^*u^*
				\arrow[dd, "\LL\delta_3^*\pi_3^\times\ps^*u^*"]  \\
				%%%%%%%%%%%%%%%%%%%%%%%%%%%%%%
				\\
				%%%%%%%%%%%%%%%%%%%%%%%%%%%%%%
				v^{\prime *} \LL\delta_2^*u^{\prime\prime *}\pi_1^\times f^* \arrow[d, "\ps^*\pi_1^\times f^*"']
				\arrow[r, "v^{\prime *}\LL\delta_2^* \phi_{\mbox{\tiny$\diamondsuit^\prime$}}f^*"]
				\arrow[rrdd, "{\mbox{\scriptsize{$(4)$}}}", phantom]
				& v^{\prime *} \LL\delta_2^*\pi_2^\times u^{\prime *}f^*
				\arrow[uu, "v^{\prime*}\LL\delta_2^*\pi_2^\times\ps^*"] \arrow[r, "v^{\prime *} \LL\delta_2^*\pi_2^\times\ps^*"]
				& v^{\prime *}\LL\delta_2^*\pi_2^\times  g^*u^*
				\arrow[dd, equal]
				\arrow[rdd, "{\mbox{\scriptsize{$(5)$}}}", phantom]
				& \LL\delta_3^*\pi_3^\times h^* v^*u^*
				\arrow[dd, equal]  \\
				%%%%%%%%%%%%%%%%%%%%%%%%%%%%%%
				v^{\prime *} u^{\prime *}\LL\delta_1^*\pi_1^\times f^*
				\arrow[d, equal]
				&
				&
				&   \\
				%%%%%%%%%%%%%%%%%%%%%%%%%%%%%%
				v^{\prime *}u^{\prime *}f^!
				\arrow[rr, "v^{\prime *}\theta_{\mbox{\scriptsize$\diamondsuit$}}"]
				&
				& v^{\prime *}g^!u^{ *}
				\arrow[r, "\theta_{\mbox{\tiny$\heartsuit$}}u^*"]
				& h^!v^*u^*                                                     
				%%%%%%%%%%%%%%%%%%%%%%%%%%%%%%
			\end{tikzcd}
		\end{center}
		%%%%%%%%%%
		Subdiagram (1) corresponds to the definition of the transformation $\theta_{\mbox{\tiny${\left(\hspace{-0.75pt}{{}^{\diamondsuit}_{\heartsuit}}\hspace{-1.5pt}\right)}$}}$. Subdiagram (2) is commutative by Lemma~\ref{concatenacionx}. By properties of the pseudofunctoriality isomorphism $\ps^*$, (3) is commutative. Subdiagrams (4) and (5) are commutative by the definition of the transformations $\theta_{\mbox{\scriptsize$\diamondsuit$}}$ and $\theta_{\mbox{\scriptsize$\heartsuit$}}$, respectively.
	\end{proof}
	
	\begin{proposition}\label{f!horizontal}
		Let be given a commutative diagram in $\DGA_{\cn}^{\leq 0}$,
		%%%%%%%%%%
		\begin{equation}\label{concatenahorizontal!}
			\begin{tikzcd}[column sep =3.5em, row sep=2.5em]
				%%%%%%%%%%%%%%%%%%%%%%%%%%%%%%
				A \arrow[r, "f"] \arrow[rd, "{\mbox{\scriptsize{$\diamondsuit$}}}", phantom] \arrow[d, "u"']
				& B \arrow[r, "g"] \arrow[d, "v"] \arrow[rd, "{\mbox{\scriptsize{$\heartsuit$}}}", phantom]
				& C \arrow[d, "w"] \\
				%%%%%%%%%%%%%%%%%%%%%%%%%%%%%%
				A^\prime \arrow[r, "f^\prime"]
				& B^\prime \arrow[r, "g^\prime"]
				& C^\prime.       
				%%%%%%%%%%%%%%%%%%%%%%%%%%%%%%
			\end{tikzcd}
		\end{equation}
		%%%%%%%%%%
If the squares $\diamondsuit$ and $\heartsuit$ of flat morphisms are cocartesian, then the following diagram commutes
		%%%%%%%%%%
		\begin{equation}\label{concatenahorizontal}
			\begin{tikzcd}[column sep =4em, row sep=3em]
				%%%%%%%%%%%%%%%%%%%%%%%%%%%%%%
				w^*(g f)^! \arrow[rr, "\theta_{\mbox{\tiny{$(\hspace{-0.75pt}\diamondsuit\hspace{-0.75pt}\heartsuit\hspace{-0.5pt})$}}}"] \arrow[d, "w^*\rho{(f,g)}"']
				&
				& {(g^\prime f^\prime)}^! u^* \arrow[d, " \rho{(f^{\prime},g^{\prime})u^*} "] \\
				%%%%%%%%%%%%%%%%%%%%%%%%%%%%%%
				w^* g^! f^!\arrow[r, "\theta_{\mbox{\tiny$\heartsuit$}}f^!"]    
				& g^{\prime !} v^* f^ ! \arrow[r, "g^{\prime !}\theta_{\mbox{\scriptsize$\diamondsuit$}}"]
				& g^{\prime !} f^{\prime !} u^*         
				%%%%%%%%%%%%%%%%%%%%%%%%%%%%%%
			\end{tikzcd}
		\end{equation}
		%%%%%%%%%%

	\end{proposition}
	
	\begin{proof}
		As in the proof of the previous proposition, we extend the diagram of morphisms (\ref{concatenahorizontal!}) by adding the cocartesian squares formed by the compositions $gf$ and $g^\prime f^\prime$.
				
		%%%%%%%%%%
		\begin{equation}\label{1concatenahorizontal}
			\begin{tikzcd}[scale cd=0.9]%, column sep=7.3ex, row sep=7.3ex]
				%%%%%%%%%%%%%%%%%%%%%%%%%%%%%%
				A \arrow[rr, "f"] \arrow[rd, "gf"] \arrow[dd, "u"] 
				& 
				& B \arrow[rr, "g"] \arrow[rd, "p_2"] \arrow[dd, "v", near start]
				&
				& C \arrow[rd, "q_2"] \arrow[dd, "w", near start]
				&  \\
				%%%%%%%%%%%%%%%%%%%%%%%%%%%%%%
				& C  \arrow[rr, crossing over, "p_1", near start]
				&
				& C\otimes_A B \arrow[rr, crossing over, "q", near start]
				& 
				& C\otimes_A C \arrow[dd, "w^\prime"] \arrow[lu, "\delta"', bend right=49] \\
				%%%%%%%%%%%%%%%%%%%%%%%%%%%%%%
				A^\prime \arrow[rd, "g^\prime f^\prime"] \arrow[rr, "f^\prime", near end]
				&                                              
				& B^\prime \arrow[rd, "p_2^\prime"] \arrow[rr, "g^\prime", near end] 
				&    
				& C^\prime \arrow[rd, "q_2^\prime"]   
				&   \\
				%%%%%%%%%%%%%%%%%%%%%%%%%%%%%%
				& C^\prime \arrow[rr, "p_1^\prime"]\arrow[from=uu, crossing over, "w"', near start] 
				&
				& C^\prime\otimes_{A^\prime}B^\prime \arrow[rr, "q^\prime"]\arrow[from=uu, crossing over,  "v^\prime", near start]
				& 
				& C^\prime\otimes_{A^\prime}C^\prime \arrow[lu, "\delta^\prime"', bend right=49]
				%%%%%%%%%%%%%%%%%%%%%%%%%%%%%%
			\end{tikzcd}
		\end{equation}
		%%%%%%%%%%
		Leaving aside the morphisms $\delta$ and $\delta^\prime$, the diagram is obtained by concatenating two cubes. Stretching a little bit the original notation we denote the cube on the left by $\diamondsuit$ and the one on the right by $\heartsuit$. For the faces of each cube we use the notation introduced in \ref{cuborubik}. Note that the front face of the diagram, namely the concatenation $(\diamondsuit_{\Sb}\heartsuit_{\Sb})$, is exactly the diagram of morphisms of differential graded algebras in the statement.
		
		As in the proof of the previous proposition, we decompose the transformations in diagram (\ref{concatenahorizontal})
		using commutativity of diagram (\ref{1concatenahorizontal}). In this way we construct the diagram on page~\pageref{2concatenahorizontal}, whose outer border coincides with (\ref{concatenahorizontal!}), so commutativity of each subdiagram implies the stated result.
		
		Subdiagram (1) corresponds to the definition of the transformation $\theta$ for the square $(\diamondsuit_{\Sb}\heartsuit_{\Sb})$, (8) is trivially commutative, and (2) is commutative by Lemma~\ref{concatenacionx}. The subdiagrams labeled (3) are commutative by Proposition~\ref{cambiobase!x}. Naturality of the transformations $\theta_{\heartsuit_\Sf}$ and $\theta_{\diamondsuit_\Su}$ guarantees that (4) is commutative, and naturality of $\theta_{\diamondsuit_\Sb}$ and $\theta_{\heartsuit_\Su}$ guarantees that (7) is commutative. The vertical concatenations of squares $\binom{\diamondsuit_{\Su}}{\diamondsuit_{\Sf}}$ and $\binom{\diamondsuit_{\Sb}}{\diamondsuit_{\Sd}}$ share the same outer diagram, and as a consequence of Proposition~\ref{f!vertical}, diagram (5) is commutative. Commutativity of (6) is justified analogously using diagrams $\binom{\heartsuit_{\Su}}{\heartsuit_{\Sf}}$ and $\binom{\heartsuit_{\Sb}}{\heartsuit_{\Sd}}$.       
				
		%%%%%%%%%%
		\[
		\label{2concatenahorizontal}
		\vspace{0,75cm}
		\begin{tikzcd}[scale cd=0.87, column sep=10ex, row sep=7ex]
			%%%%%%%%%%%%%%%%%%%%%%%%%%%%%%
			w^*(gf)^!
			\arrow[rr,   "{\mbox{\scriptsize{$\theta_{\mbox{\tiny{$(\hspace{-0.75pt}\diamondsuit_{\Sb}\hspace{-0.75pt}\heartsuit_{\Sb}\hspace{-0.5pt})$}}}$}}}"]
			\arrow[d, equal]
			\arrow[rrdd, "{\mbox{\scriptsize{$(1)$}}}", phantom]
			& 
			& (g^\prime f^\prime)^! u^*
			\arrow[d, equal]  \\
			%%%%%%%%%%%%%%%%%%%%%%%%%%%%%%
			w^*\LL \delta^*(q p_1)^\times (gf)^*
			\arrow[d, "{\mbox{\scriptsize{$\ps^*(q p_1)^\times (gf)^*$}}}"]
			& 
			& \LL \delta^{\prime *}(q^\prime p_1^\prime)^\times(g^\prime f^\prime)^* u^*
			\arrow[d, "{\mbox{\scriptsize{$\LL \delta^{\prime *}(q^\prime p^\prime_1)^\times \ps^*$}}}"'] \\
			%%%%%%%%%%%%%%%%%%%%%%%%%%%%%%
			\LL \delta^{\prime *}w^{\prime *}(q p_1)^\times (gf)^*
			\arrow[rr, "{\mbox{\scriptsize{$\LL \delta^{\prime*}\phi_{\mbox{\tiny{$(\hspace{-0.75pt}\diamondsuit_{\Sf}\hspace{-0.75pt}\heartsuit_{\Sf}\hspace{-0.5pt})$}}}(gf)^*$}}}"]
			\arrow[d, "{\mbox{\scriptsize{$\LL \delta^{\prime *}w^{\prime *}\ps^\times (gf)^*$}}}"]
			\arrow[rrd, "{\mbox{\scriptsize{$(2)$}}}", phantom]
			& 
			& \LL \delta^{\prime *}(q^\prime p_1^\prime)^\times w^{*}(gf)^*
			\arrow[d, "{\mbox{\scriptsize{$\LL \delta^{\prime *}\ps^\times w^{*}(gf)^*$}}}"'] \\
			%%%%%%%%%%%%%%%%%%%%%%%%%%%%%%
			\LL \delta^{\prime *}w^{\prime *}q^\times p_1^\times (gf)^*
			\arrow[r,   "{\mbox{\scriptsize{$\LL \delta^{\prime *}\phi_{\mbox{\tiny{$\heartsuit_{\Sf}$}}}p_1^\times(gf)^*$}}}"] 
			\arrow[dd,  "{\mbox{\scriptsize{$\LL \delta^{\prime *}w^{\prime *}\psi(q)\psi(p_1)(gf)^*$}}}", near start]
			\arrow[rdd, "\hspace{2cm}{\mbox{\scriptsize{$(3)$}}}", phantom]
			& \LL \delta^{\prime *}q^{\prime \times}v^{\prime *}p_1^\times(gf)^*
			\arrow[r,   "{\mbox{\scriptsize{$\LL \delta^{\prime *}q^{\prime \times}\phi_{\mbox{\tiny{$\diamondsuit_{\Sf}$}}}(gf)^*$}}}"]
			\arrow[dd,  "{\mbox{\scriptsize{$\LL \delta^{\prime *}\psi(q)v^{\prime *}\psi(p_1)(gf)^*$}}}", near start]
			\arrow[rdd, "{\mbox{\scriptsize{$(3)$}}}", phantom]
			& \LL \delta^{\prime *}q^{\prime\times}p_1^{\prime\times}w^{*}(gf)^*
			\arrow[dd,  "{\mbox{\scriptsize{$\LL \delta^{\prime *}\psi(q^\prime)\psi(p_1) w^{ *}(gf)^*$}}}"', near end] \\
			%%%%%%%%%%%%%%%%%%%%%%%%%%%%%%
			\\
			%%%%%%%%%%%%%%%%%%%%%%%%%%%%%%
			\LL \delta^{\prime *}w^{\prime *}q^!p_1^!(gf)^*
			\arrow[r,   "{\mbox{\scriptsize{$\LL \delta^{\prime *}\theta_{\mbox{\tiny{$\heartsuit_{\Sf}$}}}p_1^!(gf)^*$}}}"']
			\arrow[dd,  "{\mbox{\scriptsize{$\LL \delta^{\prime *}w^{\prime *}q^!\theta_{\mbox{\tiny{$\diamondsuit_{\Su}$}}}^{-1}$}}}"]
			\arrow[rdd, "\hspace{2cm}{\mbox{\scriptsize{$(4)$}}}", phantom]
			& \LL \delta^{\prime *}q^{\prime !}v^{\prime *}p_1^!(gf)^*
			\arrow[r,   "{\mbox{\scriptsize{$\LL \delta^{\prime *}q^{\prime !}\theta_{\mbox{\tiny{$\diamondsuit_{\Sf}$}}}(gf)^*$}}}"']
			\arrow[dd,  "{\mbox{\scriptsize{$\LL \delta^{\prime *}q^!v^{\prime *}\theta_{\mbox{\tiny{$\diamondsuit_{\Su}$}}}^{-1}$}}}"]
			\arrow[rddd,"{\mbox{\scriptsize{$(5)$}}}", phantom] 
			& \LL \delta^{\prime *}q^{\prime !}p_1^{\prime !}w^{*}(gf)^*
			\arrow[dd, "{\mbox{\scriptsize{$\LL \delta^{\prime *}q^{\prime !}p_1^{\prime !}\ps^{*}$}}}"']\\
			%%%%%%%%%%%%%%%%%%%%%%%%%%%%%%
			\\                          
			%%%%%%%%%%%%%%%%%%%%%%%%%%%%%%
			\LL \delta^{\prime *}w^{\prime *}q^!p_2^*f^!
			\arrow[r,   "{\mbox{\scriptsize{$\LL \delta^{\prime *}\theta_{\mbox{\tiny{$\heartsuit_{\Sf}$}}}p_2^* f^!$}}}"']
			\arrow[ddd, "{\mbox{\scriptsize{$\LL \delta^{\prime *}w^{\prime *}\theta_{\mbox{\tiny{$\heartsuit_{\Su}$}}}^{-1}f^!$}}}"]
			& \LL \delta^{\prime *}q^{\prime !}v^{\prime *}p_2^* f^!
			\arrow[d, "{\mbox{\scriptsize{$\LL \delta^{\prime *}\ps^*f^!$}}}"']
			& \LL \delta^{\prime *}q^{\prime !}p_1^{\prime !}(g'f')^*u^*
			\arrow[d, "{\mbox{\scriptsize{$\LL \delta^{\prime *}\theta_{\mbox{\tiny{$\diamondsuit_{\Sd}$}}}^{-1}u^*$}}}"']      \\
			%%%%%%%%%%%%%%%%%%%%%%%%%%%%%%
			{\quad}\arrow[rddd, "\hspace{0.8cm}{\mbox{\scriptsize{$(6)$}}}", phantom]
			& \LL \delta^{\prime *}q^{\prime !}p_2^{\prime *} v^* f^!
			\arrow[r,   "{\mbox{\scriptsize{$\LL \delta^{\prime *}q^{\prime !}p_2^{\prime *}\theta_{\mbox{\tiny{$\diamondsuit_{\Sb}$}}}$}}}"]
			\arrow[dd,  "{\mbox{\scriptsize{$\LL \delta^{\prime *}\theta_{\mbox{\tiny{$\heartsuit_{\Sd}$}}}^{-1}v^* f^!$}}}"']
			\arrow[rdd, "{\mbox{\scriptsize{$(7)$}}}\hspace{2cm}", phantom]
			& \LL \delta^{\prime *}q^{\prime !}p_2^{\prime *}f^{\prime !}u^*
			\arrow[dd,  "{\mbox{\scriptsize{$\LL \delta^{\prime *}\theta_{\mbox{\tiny{$\heartsuit_{\Sd}$}}}^{-1}f^{\prime!}u^*$}}}"']      \\
			%%%%%%%%%%%%%%%%%%%%%%%%%%%%%%
			\\
			%%%%%%%%%%%%%%%%%%%%%%%%%%%%%%
			\LL \delta^{\prime *}w^{\prime *}q_2^*g^! f^!
			\arrow[d, "\ps^*g^! f^!"]
			& \LL \delta^{\prime *}q_2^{\prime *}g^{\prime !}v^* f^!
			\arrow[r,  "{\mbox{\scriptsize{$\LL \delta^{\prime *}q_2^{\prime *}g^{\prime !}\theta_{\mbox{\tiny{$\diamondsuit_{\Sb}$}}}$}}}"]
			\arrow[d,  "{\mbox{\scriptsize{$\ps^*g^{\prime !}v^* f^!$}}}"']
			\arrow[rd, "{\mbox{\scriptsize{$(8)$}}}", phantom]
			& \LL \delta^{\prime *}q_2^{\prime *}g^{\prime !}f^{\prime !}u^*
			\arrow[d,  "{\mbox{\scriptsize{$\ps^*g^{\prime !}f^{\prime !}u^*$}}}"']\\
			%%%%%%%%%%%%%%%%%%%%%%%%%%%%%%
			w^*g^!f^!
			\arrow[r, "{\mbox{\scriptsize{$\theta_{\mbox{\tiny{$\heartsuit_{\Sb}$}}}f^!$}}}"]
			& g^{\prime !}v^*f^!
			\arrow[r, "{\mbox{\scriptsize{$g^{\prime!}\theta_{\mbox{\tiny{$\diamondsuit_{\Sb}$}}}$}}}"]
			& g^{\prime !}f^{\prime !}u^*                                                                                                                                                 
			%%%%%%%%%%%%%%%%%%%%%%%%%%%%%%
		\end{tikzcd}
		\qedhere
		\]
		%%%%%%%%%%
	\end{proof}
	
	Finally, we prove associativity of the transformation $\rho {(-,-)}$.
	\begin{proposition}[\textbf{Associativity}]\label{asociatividadcomposicion}
		For any composable flat morphisms in $\DGA_{\cn}^{\leq 0}$, $A\stackrel{f}\to B\stackrel{g}\to C\stackrel{h}\to D$, the diagram
		%%%%%%%%%%
		\begin{equation}
			\label{Asocps!}
			\begin{tikzcd}[column sep=11ex, row sep=7ex]
				%%%%%%%%%%%%%%%%%%%%%%%%%%%%%%
				(hgf)^! N \arrow[d, "{\rho{(f,hg)}}"'] \arrow[r, "{\rho{(gf,h)}}"] & h^!(gf)^! N \arrow[d, "{h^!\rho{(f,g)}}"] \\
				%%%%%%%%%%%%%%%%%%%%%%%%%%%%%%
				(hg)^!f^! N \arrow[r, "{\rho{(g,h)}f^!}"]                   & h^!g^!f^! N
				%%%%%%%%%%%%%%%%%%%%%%%%%%%%%%                       
			\end{tikzcd}
		\end{equation}
		%%%%%%%%%%
		is commutative for any $N \in \D^+(A)$.
	\end{proposition}
	
	\begin{proof}
		Consider the diagram of morphisms of differential graded algebras
		%%%%%%%%%%
		\begin{center}
			\begin{tikzcd}[column sep =4em, row sep=3em]
				%%%%%%%%%%%%%%%%%%%%%%%%%%%%%%
				A \arrow[r, "f"] \arrow[d, "hgf"'] \arrow[rd, "{\mbox{\scriptsize{$\diamondsuit$}}}", phantom]
				& B \arrow[r, "g"] \arrow[d, " p_2"] \arrow[rd, "{\mbox{\scriptsize{$\heartsuit$}}}", phantom]
				& C \arrow[r, "h"] \arrow[d, " q_2"] \arrow[rd, "{\mbox{\scriptsize{$\spadesuit$}}}", phantom]
				& D \arrow[d, " \pi_2"]
				& \\
				%%%%%%%%%%%%%%%%%%%%%%%%%%%%%%
				D \arrow[r, " p_1"]   \arrow[rrr, "\pi_1"', bend right=20]
				& D\otimes_A B \arrow[r, " q"]
				& D\otimes_A C \arrow[r, " t"] 
				& D\otimes_AD\arrow[r, "\delta"]
				& D     
				%%%%%%%%%%%%%%%%%%%%%%%%%%%%%%
			\end{tikzcd}
		\end{center}
		%%%%%%%%%%
		With the notation established in this diagram, we can expand the diagram in the statement as shown in the diagram on page \pageref{DiagramaAsociatividad}, where we omit $N$ for clarity. Commutativity of (\ref{Asocps!})
		follows from commutativity of each subdiagram in the diagram on page \pageref{DiagramaAsociatividad}.
		
		Subdiagrams $(3)$ and $(4)$ of this diagram are commutative because the base-change transformation $\theta$ is compatible with horizontal concatenation (a property proved in Proposition~\ref{f!horizontal}). Subdiagrams $(1)$ and $(5)$ are commutative by naturality of the transformations involved. It remains to prove that subdiagram $(1)$ is also commutative.
		\newpage
		%%%%%%%%%%
		\begin{center}\label{DiagramaAsociatividad}
			\begin{tikzcd}[row sep= 6ex, column sep= 8.2ex]
				%%%%%%%%%%%%%%%%%%%%%%%%%%%%%%
				(hgf)^! = \LL\delta^* \pi_1 ^\times (hgf)^*
				\arrow[d, "{\mbox{\scriptsize{$\LL\delta^*\psi( \pi_1)(hgf)^*$}}}"]
				&  &          \\
				%%%%%%%%%%%%%%%%%%%%%%%%%%%%%%
				\LL\delta^* \pi_1^!(hgf)^*
				\arrow[r, "{\mbox{\scriptsize{$\text{via\,\,}\rho {(qp_1, t)}$}}}"]
				\arrow[dd, "{\mbox{\scriptsize{$\text{via\,\,}\rho {(p_1, tq)}$}}}"]
				\arrow[rdd, "{\mbox{\scriptsize{$(1)$}}}", phantom]
				& \LL\delta^* t^!( q p_1)^!(hgf)^*
				\arrow[dd, "{\mbox{\scriptsize{$\text{via\,\,} \rho {(p_1, q)}$}}}"']
				\arrow[r, "{\mbox{\scriptsize{$\LL\delta^* t^!\theta(\diamondsuit\heartsuit)^{-1}$}}}"]
				\arrow[rdddddd, "{\mbox{\scriptsize{$(3)$}}}", phantom]
				& \LL\delta^* t^! q_2^*(gf)^!
				\arrow[dd, "{\mbox{\scriptsize{$\LL\delta^*\theta(\spadesuit)^{-1}(gf)^!$}}}"'] \\
				%%%%%%%%%%%%%%%%%%%%%%%%%%%%%%
				&  &  \\
				%%%%%%%%%%%%%%%%%%%%%%%%%%%%%%
				\LL\delta^*( t q)^! p_1^!(hgf)^*
				\arrow[r, "{\mbox{\scriptsize{$\text{via\,\,} \rho {(q,t)}$}}}"]
				\arrow[dd, "{\mbox{\scriptsize{$\LL\delta^*( t q)^!\theta_{\mbox{\scriptsize$\diamondsuit$}}^{-1}$}}}", near start]
				\arrow[rdd, "{\mbox{\scriptsize{$(2)$}}}", phantom]
				& \LL\delta^* t^! q^! p_1^!(hgf)^*
				\arrow[dd, "{\mbox{\scriptsize{$\LL\delta^* t^! q^!\theta_{\mbox{\scriptsize$\diamondsuit$}}^{-1}$}}}"', near end]
				& \LL\delta^* \pi_2^*h^!(gf)^!
				\arrow[dddd, "{\mbox{\scriptsize{$\LL\delta^* \pi_2^*\rho{(f,g)}$}}}"']   \\
				%%%%%%%%%%%%%%%%%%%%%%%%%%%%%%
				&  &  \\
				%%%%%%%%%%%%%%%%%%%%%%%%%%%%%%
				\LL\delta^*( t q)^! p_2^*f^!
				\arrow[r, "{\mbox{\scriptsize{$\text{via\,\,}\rho {(q,t)}$}}}"]
				\arrow[ddd, "{\mbox{\scriptsize{$\LL\delta^*\theta(\heartsuit\spadesuit)^{-1}f^!$}}}", near end]
				\arrow[rddd, "{\mbox{\scriptsize{$(4)$}}}", phantom]
				& \LL\delta^* t^! q^! p_2^*f^!
				\arrow[dd, "{\mbox{\scriptsize{$\LL\delta^*t^!\theta(\heartsuit)^{-1}f^!$}}}"']
				& \\
				%%%%%%%%%%%%%%%%%%%%%%%%%%%%%%
				&  &  \\
				%%%%%%%%%%%%%%%%%%%%%%%%%%%%%%                 
				& \LL\delta^* t^! q_2^*g^!f^!
				\arrow[r, "{\mbox{\scriptsize{$\LL\delta^*\theta(\spadesuit)^{-1}g^!f^!$}}}"]
				& \LL\delta^* \pi_2^*h^!g^!f^!
				\arrow[d, equal]  \\
				%%%%%%%%%%%%%%%%%%%%%%%%%%%%%%
				\LL\delta^* \pi_2^*(hg)^!f^!
				\arrow[rr,"{\mbox{\scriptsize{$\LL\delta^*\pi_2^*\rho {(g,h)}f^!$}}}"]
				\arrow[d, "{\mbox{\scriptsize{$\text{via\,\,}\ps^*$}}}"]
				\arrow[rrd, "{\mbox{\scriptsize{$(5)$}}}", phantom]
				& {}
				& \LL\delta^* \pi_2^*h^!g^!f^!
				\arrow[d, "{\mbox{\scriptsize{$\text{via\,\,}\ps^*$}}}"']\\
				%%%%%%%%%%%%%%%%%%%%%%%%%%%%%%
				(hg)^!f^!
				\arrow[rr,"{\mbox{\scriptsize{$\rho {(g,h)}f^!$}}}"']
				& 
				& h^!g^!f^! 
				%%%%%%%%%%%%%%%%%%%%                                                  
			\end{tikzcd}
		\end{center}
		%%%%%%%%%%
Observe that subdiagram $(1)$ is obtained by evaluating the lower face of the cube on page \pageref{cuboasoc!} at $M=(hgf)^*N$. The top face of cube (\ref{cuboasoc!}) commutes by pseudofunctoriality of $\ps^\times$, while the vertical faces commute by Proposition~\ref{AyudaCubo}. Since $hgf$ is flat, for every $N\in \D^+(A)$ we have $M=(hgf)^*N\in \D^+(D)$. Moreover, the morphisms $\pi_1\colon D\to D \otimes_A D$ and $\delta\colon B\to C$ satisfy the hypotheses of Proposition~\ref{lemaprevio2}; hence $\LL\delta^*\psi(\pi_1)M$ is an isomorphism. Therefore, commutativity of the vertical faces together with commutativity of the top face of (\ref{cuboasoc!}) (evaluated at $M$) implies commutativity of the lower face, and thus commutativity of subdiagram $(1)$.
		
		%%%%%%%%%%%%%%%%
		{\small
			\begin{equation}
				\label{cuboasoc!}
				\begin{tikzcd}[row sep= 9ex, column sep= 6ex]
					%%%%%%%%%%%%%%%%
					\LL\delta^*\pi_1^\times \arrow[rr, "{\LL\delta^*\ps^\times}"] \arrow[dd, "\LL\delta^*\psi( \pi_1)"'] \arrow[rd, "{\LL\delta^*\ps^\times}"]
					&      
					& \LL\delta^* t^\times( q p_1)^\times \arrow[rd, "{\LL\delta^* t^\times\ps^\times}"] \arrow[dd, "\LL\delta^*\psi( t)\psi( q p_1)"', near end]
					& \\
					%%%%%%%%%%%%%%%%%%%%%%%%%%%%%%%%
					& \LL\delta^*( t q)^\times p_1^\times \arrow[rr, crossing over, "{\LL\delta^*\ps^\times  p_1^\times}", near start]
					&
					& \LL\delta^* t^\times q^\times p_1^\times \arrow[dd, "\LL\delta^*\psi( t)\psi( q)\psi( p_1)"',near start] \\
					%%%%%%%%%%%%%%%%%%%%%%%%%%%%%%%%
					\LL\delta^* \pi_1^! \arrow[rr, "{\LL\delta^*\ps^!}",near start] \arrow[rd, "{\LL\delta^*\ps^!}"']
					&
					& \LL\delta^* t^!( q p_1)^! \arrow[rd, "{\LL\delta^* t^!\ps^!}",near start]
					& \\
					%%%%%%%%%%%%%%%%%%%%%%%%%%%%%%%%
					& \LL\delta^*( t q)^! p_1^! \arrow[rr, "{\LL\delta^*\ps^! p_1^!}"] \arrow[from=uu, crossing over, "\LL\delta^*\psi( t q)\psi( p_1)",near end]                                                                   &                                                                                                                                                    & \LL\delta^* t^! q^! p_1^!                                                                       
					%%%%%%%%%%%%%%%%
				\end{tikzcd}
			\end{equation}
		}
		%%%%%%%%%%%%%%%%
	\end{proof}
	
	Let ${\DGA_{\cn}^{\leq 0}|}_{\fl}$ be the category whose objects are those of $\DGA_{\cn}^{\leq 0}$ and whose morphisms are flat morphisms of differential graded algebras:
	\begin{theorem}\label{!pseudofunctor}
		The correspondence
		\begin{align*}
			(-)^!\colon {\DGA_{\cn}^{\leq 0}|}_{\fl} \lto \cat,
		\end{align*}
		which assigns to each DG-algebra $A$ the category $\D^+(A)$, and to each morphism $f\colon A\to B$ the functor $f^!\colon \D^+(A)\to \D^+(B)$, is a pseudofunctor.
	\end{theorem}
	\begin{proof}
		Propositions~\ref{f!vertical}, \ref{f!horizontal}, and \ref{asociatividadcomposicion} show that the assignment $(-)^!$, together with the transformation $\rho{(-,-)}$ introduced in Definition~\ref{defps!}, is a pseudofunctor.  
	\end{proof}

		%%%%%%%%%%%%%%%%%%%%%%%%%%%%%%%%%%%%%%%%%%%%%%%%%%%%%%%%%%%%%%%%%%%%%%%%%%
\section{Exceptional inverse image via dualizing complexes}
		%%%%%%%%%%%%%%%%%%%%%%%%%%%%%%%%%%%%%%%%%%%%%%%%%%%%%%%%%%%%%%%%%%%%%%%%%%
		
		We have proved that the correspondence $(-)^!$ for morphisms in $\DGA_{\cn}^{\leq0}$ is a pseudofunctor. In this final section we show that our definition of the exceptional inverse image functor for flat morphisms of DG-algebras agrees with the proposal in \cite{S1} under the additional hypothesis of existence of dualizing complexes. 
		
		\begin{notation}\label{twistshaul}
			To avoid confusion, we write $f^{[!]}$ for the definition of the exceptional inverse image functor proposed in \cite{S1}, and we reserve the notation $f^!$ for our construction (see (\ref{DGdefinition!})).
		\end{notation}
		
		Recall that a morphism of commutative rings $f\colon A\to B$ is of \textit{finite type} if $B$ is finitely generated as an $A$-algebra, that is, if $B$ is an $A$-algebra isomorphic to a quotient of a polynomial ring $A[x_1,\ldots, x_n]$ for some $n\in \mathbb{N}$. A morphism of commutative rings $f\colon A\to B$ is said to be \textit{essentially of finite type} if it admits a factorization $f=f_2\circ f_1$,
		\begin{center}
			\begin{tikzcd}
				A \arrow[r, "f_1"] \arrow[rr, "f", bend left=39] & C \arrow[r, "f_2"] & B,
			\end{tikzcd}
		\end{center}
		where $f_1$ is a finite type morphism and $f_2$ is the natural morphism corresponding to localization of $C$ at a multiplicative subset.

		\begin{definition}\label{esencialmente tipo finito}
			Let $\mathbb{K}$ a commutative ring  and $A$ a commutative DG-algebra over $\mathbb{K}$. We say that $A$ is \emph{cohomologically essentially of finite type} over $\mathbb{K}$ if $A$ is cohomologically noetherian and the composition $\mathbb{K}\to A\to\Ho^0(A)$ is an essentially finite type morphism of rings. 
		\end{definition}

		\begin{notation}
			\label{Defeftf}
			We denote by $\DGA^{\leq0}_{\eftf|\mathbb{K}}$ the full subcategory of $\DGA_{\cn|\mathbb{K}}^{\leq 0}$ whose objects are commutative DG-algebras that are cohomologically essentially of finite type over $\mathbb{K}$ and flat over $\mathbb{K}$.
			
			The hypotheses in \cite{S1} are more general; there the author considers commutative DG-algebras, cohomologically essentially of finite type over $\mathbb{K}$, that have {\guillemotleft{finite flat dimension}\guillemotright} over $\mathbb{K}$. The original motivation was to establish base change for the exceptional inverse image on cartesian squares of affine schemes that are not necessarily tor-independent. However, his exceptional inverse image is only defined for DG-modules with finitely generated homology.
		\end{notation}
		
		\begin{cosa}
			\label{defconcentraci\'on} Let $A$ be a differential graded algebra and $N\in \D(A)$ a DG-module. If $N\in \D^+(A)$, we write $\inf_\Ho(N):=\inf\{i\in\mathbb{Z}\, |\, \Ho^i(N)\neq 0 \}$; otherwise, if $N\notin \D^+(A)$, we write $\inf_\Ho(N)=-\infty$. If $N\in \D^-(A)$, we write $\sup_\Ho (N):=\sup\{i\in\mathbb{Z}\ |\ \Ho^i(M)\neq 0 \}$; if $N\notin \D^-(A)$, we set $\sup_\Ho(N)=\infty$.
			We say that $N$ has \emph{finite cohomological amplitude} if $\inf_\Ho(N)=r$ and $\sup_\Ho (N)=s$ are integers. We also use the standard notation $\D^{\leq n}(A)$ (resp. $\D^{\geq n}(A)$) for the full subcategory of $\D(A)$ consisting of objects such that $\sup_\Ho (N)\leq n$ (resp. such that $\inf_\Ho (N)\geq n$).

			We say that a covariant $\Delta$-functor $F \colon \D(A)\to \D(B)$ is bounded above (resp. bounded below) if there exists an integer $d$ such that $F(\D^{\leq n}(A))\subset \D^{\leq n+d}(B)$ (resp. an integer $r$ such that $F(\D^{\geq n}(A))\subset \D^{\geq n-r}(B)$); the $\Delta$-functor $F$ is bounded if it is both bounded above and bounded below.
			For a contravariant $\Delta$-functor $G \colon \D(A)\to \D(B)$, we use the same terminology applied to the associated covariant functor $G \colon \D(A)^\op\to \D(B)$.
			
			In particular, a DG-module $M\in \D(A)$ is said to have \emph{finite flat dimension} if $M\otimes^{\LL}_A - \colon \D(A) \to \D(A)$ is a bounded $\Delta$-functor, and it is said to have \emph{finite injective dimension} if $\rhom_A^\bullet (-,M) \colon \D(A) \to \D(A)$ is a bounded $\Delta$-functor.
		\end{cosa}

		\begin{cosa}[Dualizing DG-modules]

			Let $A$ be a cohomologically noetherian DG-algebra. A DG-module $\Rdualizante\in \D_{\f}^{\bb}(A)$ is a DG-\emph{dualizing module} over $A$ if it has finite injective dimension, and the canonical morphism $A\to\rhom^\bullet_A(\Rdualizante,\Rdualizante)$ is an isomorphism.

			If $\Rdualizante$ is a DG-dualizing module over $A$, then for each module $M\in \D_{\f}(A)$, the canonical morphism $M\to \rhom^\bullet_A(\rhom^\bullet_A(M,\Rdualizante),\Rdualizante)$ is an isomorphism, so $\Rdualizante$ determines an anti-equivalence of categories \cite[Proposition 7.2]{Y2}.
			\[
			\Du_{\Rdualizante}:=\rhom^\bullet_A(-,\Rdualizante)\colon \D_{\f}^{\star }(A)\lto \D_{\f}^{{-}\,\star }(A)
			\]
			where $\star$ denotes any boundedness condition ($+$, $-$, or unbounded), and $-\star$ is the opposite boundedness condition.

			As in \cite{S1}, we work in a relative setting. Fix a base commutative algebra $\mathbb{K}$, taken to be a Gorenstein commutative ring of finite Krull dimension. In particular, under these hypotheses, the ring $\mathbb{K}$ itself is a $\mathbb{K}$-dualizing module. We focus on the full subcategory of $\DGA_{\cn|\mathbb{K}}^{\leq 0}$ whose objects are DG-algebras essentially of finite type and flat over $\mathbb{K}$, namely $\DGA_{\eftf|\mathbb{K}}^{\leq 0}$. If $A\in \DGA_{\eftf|\mathbb{K}}^{\leq 0}$ then $A$ comes with its structural morphism, denoted $\sigma\colon\mathbb{K}\to A$.
			
			Let $A$ be a DG-algebra in $\DGA_{\eftf|\mathbb{K}}^{\leq 0}$. If $\Rdualizante$ is a DG-dualizing module over $A$, then $\Rdualizante$ has finite flat dimension over $\mathbb{K}$ \cite[Proposition 2.9]{S1}.
			
			A \textit{rigid dualizing} DG-module over $A$ \textit{relative to} $\mathbb{K}$ is a pair $(\Rdualizante,\varphi)$ consisting of a DG-dualizing module $\Rdualizante$ over $A$ together with an isomorphism in $\D(A)$
			
				\[
				\varphi \colon \Rdualizante\liso \rhom_{A_{\mathbb{K}}^{\e}}(A,\Rdualizante\boxtimes_{\mathbb{K}} \Rdualizante),
				\]
				where $M\boxtimes_{\mathbb{K}} N:=\pi_1^*M\otimes_{A_{\mathbb{K}}^{\e}} \pi_2^* N$, for all DG-modules $M, N \in \D(A)$ and $\pi_i\colon A\to A_{\mathbb{K}}^{\e}$ are the projection morphisms with $i \in \{1,2\}$.
				
			This definition of rigid dualizing module, introduced in \cite[Definition 1.1]{S1}, generalizes the notion for rings established in \cite[Definition 4.1]{YZ}, and it is a key ingredient in the definition of exceptional inverse image in \cite{S1}.
			
			For any DG-algebra $\sigma\colon\mathbb{K}\to A$ in $\DGA_{\eftf|\mathbb{K}}^{\leq 0}$, there exists a rigid dualizing complex relative to $\mathbb{K}$, denoted by $\Rdualizante_\sigma$ (see \cite[Corollary 3.10]{S1}).
		\end{cosa}
		
		In Proposition~\ref{prop5.5}, we check that for a DG-algebra $\sigma\colon \mathbb{K}\to A$ in $\DGA_{\eftf|\mathbb{K}}^{\leq 0}$, applying the functor $\sigma^!$ to the canonical dualizing complex of the base ring $\mathbb{K}$ gives a dualizing complex in the target category. We use the following theorem proved by Shaul, which generalizes the previous result for commutative rings established in \cite[Theorem 4.1 (1)]{AILN}. The theorem states:
		
		\begin{theorem} \cite[Theorem 5.5]{S1} %\label{5.5S1}
			Let $\mathbb{K}$ be a Gorenstein ring of finite Krull dimension and $\sigma\colon \mathbb{K}\to A$ a DG-algebra in $\DGA_{\eftf|\mathbb{K}}^{\leq 0}$.
			If $N\in \D_{\f}^-(A)$ and $M\in\D_\f^{\bb}(A)$ are such that $M$ has finite flat dimension over $\mathbb{K}$, then one has a canonical isomorphism
				\begin{equation}\label{isodulalizante}
					\rhom^\bullet_{A\otimes_{\mathbb{K}}A}(A,M\boxtimes_{\mathbb{K}}N)\cong
					\rhom^\bullet_A(\rhom^\bullet_A(M,\Rdualizante_\sigma),N).
				\end{equation}
		\end{theorem}
		%\begin{proof}
		%    \cite[Theorem 5.5]{S1}.
		%\end{proof}
		
		\begin{cosa}
			If in isomorphism (\ref{isodulalizante}) we replace $M$ by its dual $\rhom^\bullet_A(M,\Rdualizante_\sigma)$, then using the canonical isomorphism $M\liso \Du_{\Rdualizante_\sigma}(\Du_{\Rdualizante_\sigma}(M))$ we obtain the generalization of formula (4.1.2) in \cite{AILN}:
				\begin{equation}
					\begin{aligned}\label{4.6.2ailn}
						\rhom^\bullet_{A\otimes_{\mathbb{K}}A}(A,\rhom^\bullet_A(M,\Rdualizante_\sigma)\boxtimes_{\mathbb{K}}N)\cong \rhom^\bullet_A(M,N) 
					\end{aligned}
				\end{equation}
		\end{cosa}
		 
		\begin{proposition}\label{prop5.5}
			Let $\mathbb{K}$ be a Gorenstein ring of finite Krull dimension and $\sigma\colon \mathbb{K}\to A$ the structural morphism of $A\in\DGA_{\eftf|\mathbb{K}}^{\leq 0}$. Then the DG-module $\sigma^!(\mathbb{K})$ is isomorphic to the rigid DG-dualizing module $\Rdualizante_\sigma$.
		\end{proposition}
		\begin{proof}
			Let us consider the canonical isomorphism
			\[
			\begin{aligned}
				\sigma^!(\mathbb{K})=\LL\delta^*\pi_1^\times \LL \sigma^*(\mathbb{K})
				&= A\otimes_{A_{\mathbb{K}}^{\e}}^{\LL}\rhom^\bullet_A(A_{\mathbb{K}}^{\e},A\otimes_{\mathbb{K}}^{\LL}\mathbb{K})\\
				&\cong A\otimes_{A_{\mathbb{K}}^{\e}}^{\LL} \rhom_{\mathbb{K}}(A,A)
			\end{aligned}
			\]
			Taking $M=A=N$ in \ref{4.6.2ailn}, we get an isomorphism 
			$\rhom_{A\otimes_{\mathbb{K}}A}(A,\Rdualizante_\sigma \boxtimes_{K} A)\cong A$. Using this isomorphism and the previous identification, we obtain the desired result. Indeed, $\sigma^!(\mathbb{K})\cong \Rdualizante_\sigma$ by means of the composition
			\[
			\begin{aligned}
				\sigma^!(\mathbb{K}) &\cong  A \otimes_{A_{\mathbb{K}}^{\e}}^{\LL}
				\rhom^\bullet_{\mathbb{K}}(A,A)\\
				&\cong  A \otimes_{A_{\mathbb{K}}^{\e}}^{\LL}
				\rhom^\bullet_{\mathbb{K}}(A,\rhom^\bullet_{A\otimes_{\mathbb{K}}A}(A,
				\Rdualizante_\sigma \boxtimes_{\mathbb{K}}A))\\
				&\overset{(1)}{\cong} A \otimes^{\LL}_{A\otimes_{\mathbb{K}}A}
				\rhom^\bullet_{A\otimes_{\mathbb{K}}A}
				(A\otimes_{\mathbb{K}}A,\Rdualizante_\sigma \boxtimes_{\mathbb{K}}A)\\                   
				&\cong A\otimes^{\LL}_{A\otimes_{\mathbb{K}}A}(\Rdualizante_\sigma \boxtimes_{\mathbb{K}} A)\\
				& =   \LL\delta^* ( \pi_1^* \Rdualizante_\sigma \otimes^{\LL}_{{A^{\e}_{\mathbb{K}}}} \pi_2^*A)\\
				&\overset{(2)}{\cong} \LL\delta^* \pi_1^* \Rdualizante_\sigma \otimes^{\LL}_A \LL\delta^* \pi_2^*A\\
				&\overset{(3)}{\cong}  \Rdualizante_\sigma \otimes^{\LL}_A A= \Rdualizante_\sigma
			\end{aligned}
			\]
		where $(1)$ is the isomorphism induced by the adjunction $\otimes^{\LL} - \rhom$, $(2)$ is induced by the monoidal structure of the functor $\LL\delta^*$, and $(3)$ by the pseudofunctoriality isomorphism $\ps^*$.\qedhere
		\end{proof}
		\begin{remark}
	This result can be regarded as the DG-algebra counterpart of the results in \cite[Corollary 3.7]{AILN} and \cite[\S 4.1.1$^\prime$]{ILN}. In commutative rings and noetherian schemes, respectively, the authors provide an expression for the rigid dualizing complex; in our context this corresponds to the identification
	\[
	\Rdualizante_\sigma= A\otimes^{\LL}_{A\otimes_{\mathbb{K}}A}\rhom^\bullet_{\mathbb{K}}(A,A).
	\]
		\end{remark}

		\begin{cosa}\label{!definitiondeshaul}
	Let us briefly discuss the definition of the exceptional inverse image functor proposed in \cite{S1}, that we denote $(-)^{[!]}$ (see notation \ref{twistshaul}). Their setting is the category $\DGA_{\eftf|\mathbb{K}}$, where $\mathbb{K}$ is a noetherian Gorenstein ring of finite Krull dimension. By Proposition \ref{prop5.5}, these hypotheses guarantee the existence of more manageable relative dualizing complexes, namely the DG-modules $\sigma^!(\mathbb{K})$ for each DG-algebra $\sigma\colon\mathbb{K}\to A$ in $\DGA_{\eftf|\mathbb{K}}^{\leq 0}$. Without loss of generality, we identify the complexes $\sigma^!(\mathbb{K})$ and $R_\sigma$.  
	
	Given a morphism $f\colon A\lto  B$ in $\DGA_{\eftf|\mathbb{K}}$, between the $\mathbb{K}$-algebras $\sigma\colon\mathbb{K}\to A$ and $\tau\colon\mathbb{K}\to B$, the functor $f^{[!]}$ is defined by
	\begin{align*}
		f^{[!]}\colon \D_{\f}^+(A)&\lto\D_{\f}^+(B),  \\
		M&\longmapsto \Du_{\Rdualizante_{\tau}}(B\otimes_A^{\LL}   \Du_{\Rdualizante_\sigma}(M))=\Du_{\Rdualizante_{\tau}}f^*\Du_{\Rdualizante_\sigma}(M)
	\end{align*}
		where $\Du_{\Rdualizante_{\tau}}(-):=\rhom^\bullet_B(-,\Rdualizante_{\tau})$ and $\Du_{\Rdualizante_{\sigma}}(-):=\rhom^\bullet_A(-,\Rdualizante_{\sigma})$.
		\end{cosa}
		
		To verify that the exceptional inverse image functor $f^!$ agrees with $f^{[!]}$ in \cite{S1}, we prove the following result (analogous to the one stated for schemes in \cite[Proposition 4.10.1]{yellow}). 
		
\begin{theorem}\label{agree}
			Let $f\colon A\to B$ be a flat morphism of DG-algebras in $\DGA_{\eftf|\mathbb{K}}$ with structural morphisms $\sigma\colon\mathbb{K}\to A$ and $\tau\colon\mathbb{K}\to B$. Then the restriction of $f^!$ to $\D_{\f}^+(A)$ determines natural isomorphisms
\[
f^!\Du_{\Rdualizante_{\sigma}}(M)\simeq \Du_{\Rdualizante_{\tau}}f^*(M),
\]
for $M\in\D_{\f}^-(A)$.
\end{theorem}
		
		\begin{proof}
			
			Let us expand the left-hand side of the formula. For $M\in\D_{\f}^-(A)$, we have that $\Du_{\Rdualizante_{\sigma}}(M)\in \D^+(A)$; hence by definition
			\[
			f^!\Du_{\Rdualizante_{\sigma}}(M)=\LL\delta^*\pi^\times f^* \Du_{\Rdualizante_{\sigma}}(M),
			\]
			where $\delta\colon A\otimes_{\mathbb{K}} A \to A$ is the multiplication morphism and $\pi\colon A \to A\otimes_{\mathbb{K}} A$ is the first projection.
			
			First, isolate the term $\pi^\times f^*\Du_{\Rdualizante_{\sigma}}(M)$. Explicitly,
			\[
			\pi^\times f^*\Du_{\Rdualizante_\sigma}(M)=\rhom^\bullet_B(B_A^{\e},B \otimes^{\LL}_A \rhom^\bullet_A(M,\sigma^!(\mathbb{K})));
			\]
since $M$ belongs to $\D_{\f}^-(A)$, $\sigma^!(\mathbb{K})$ belongs to $\D^+(A)$, and $f$ is a flat homomorphism, we can apply Lemma~\ref{13124} and conclude that this object is naturally isomorphic to $\rhom^\bullet_B(B_A^{\e},\rhom^\bullet_B(M\otimes_A B, \sigma^!(\mathbb{K})\otimes_A B))$. Then, applying the adjunction $\otimes^{\LL} - \rhom$, we obtain:
			\[
			\begin{aligned}
				\pi^\times f^*\Du_{\Rdualizante_{\sigma}}(M)
				\cong & \rhom^\bullet_B(B_A^{\e},\rhom^\bullet_B(B\otimes_A M, B \otimes_A \sigma^!(\mathbb{K})))\\ 
				\cong & \rhom^\bullet_B(B_A^{\e}\otimes_B(B \otimes_A M),B \otimes_A\sigma^!(\mathbb{K})) \\ 
				\cong & \rhom^\bullet_B(B\otimes_A M,\rhom^\bullet_B(B_A^{\e},B \otimes_A \sigma^!(\mathbb{K}) )) \\
				\cong & \rhom^\bullet_B(f^*(M), \pi^\times f^*\sigma^!(\mathbb{K}))
			\end{aligned}
			\]
			
			Finally, since $M\in\D_{\f}^-(A)$ and $f\colon A\to B$ is a flat morphism between non-positive DG-algebras, $f^*(M)=M\otimes_AB\in\D_{\f}^-(B)$, so we may apply \cite[Theorem 12.10.14]{Y1} and the pseudofunctoriality of $(-)^!$ to prove the existence of the announced isomorphism:
			
			\begin{align*}
				f^!\Du_{\Rdualizante_\sigma}(M) = \LL\delta^*\pi^\times f^*\Du_{\Rdualizante_{\sigma}}(M)
				&\cong\LL\delta^*\rhom^\bullet_B(f^*(M), \pi^\times f^*\sigma^!(\mathbb{K}))\\
				&= B \otimes_{B_A^e}^{\LL} \rhom^\bullet_B(f^*(M), \pi^\times f^*\sigma^!(\mathbb{K}))\\
				&\cong\rhom^\bullet_B(f^*(M), B \otimes_{B_A^e}^{\LL} \pi^\times f^*\sigma^!(\mathbb{K}))\\
				&= \rhom^\bullet_B(f^*(M),\LL\delta^*\pi^\times f^*\sigma^!(\mathbb{K})).\\
				&=\rhom^\bullet_B(f^*(M),f^!\sigma^!(\mathbb{K}))\\
				&\cong \rhom^\bullet_B(f^*(M), (f \sigma )^!(\mathbb{K}))\\
				&\cong \rhom^\bullet_B(f^*(M),\tau^!(\mathbb{K}))=\Du_{\Rdualizante_\tau}f^*(M). \qquad \qedhere
			\end{align*}
		\end{proof}
		
		\begin{corollary}\label{comparacion}
			Given a flat morphism of DG-algebras $f\colon A\to B$ in $\DGA_{\eftf|\mathbb{K}}$, there is an isomorphism between the functors
			\[
			f^!\colon \D_{\f}^+(A)\lto \D_{\f}^+(B)\quad \text{and}\quad f^{[!]}\colon \D_{\f}^+(A)\lto \D_{\f}^+(B)
			\]
		\end{corollary}
		\begin{proof}
			By the previous theorem, for each $M\in\D^-_{\f}(A)$ there is a natural isomorphism
			\[
			f^!\Du_{\Rdualizante_\sigma}(M)\simeq \Du_{\Rdualizante_\tau}f^*(M).
			\]
			Then, for any differential graded module $N\in \D_{\f}^+(A)$, it suffices to take $M=\Du_{\Rdualizante_\sigma}(N)\in \D^-_{\f}(A)$ and apply this isomorphism to obtain
			\[
			f^{[!]}(N):= \Du_{\Rdualizante_\tau}f^*\Du_{\Rdualizante_\sigma}(N) \simeq f^!(\Du_{\Rdualizante_\sigma}(\Du_{\Rdualizante_\sigma}(N)))\simeq f^!(N),
			\]
			as desired.
		\end{proof}

%:bibliografia					


\begin{thebibliography}{ABCD}


\bibitem[AJL]{AJLo2} Alonso Tarr{\'{\i}}o, L.; Jerem{\'{\i}}as
L{\'o}pez, A.; Loureiro Novo, E.: 
Colocalizing Subcategories on Differentially Graded Algebras. In: Martsinkovsky, A. (ed.) \textit{Functor and Tensor Categories, Models, and Systems. ECM 2024.} Springer Proceedings in Mathematics \& Statistics, v. \textbf{521}. Springer, Cham. 

\bibitem[AJS]{AJS3} Alonso Tarr{\'{\i}}o, L.; Jerem{\'{\i}}as
L{\'o}pez, A.; Souto Salorio, M. J.: Bousfield localization on formal schemes. \textit{J. Algebra} \textbf{278} (2004), no. 2, 585--610.

\bibitem[AILN]{AILN} Avramov, L.L.; Iyengar, S.B.; Lipman, J.; Neeman, A.; Nayak, S.: Reduction of derived Hochschild functors over commutative algebras and schemes. \textit{Advances in Mathematics} \textbf{223} (2010), pp. 735--772.


\bibitem[D]{D} Deligne, P.:
Le théorème de plongement de Nagata. \textit{Kyoto J. Math.} \textbf{50} (2010), no. 4, pp. 661670.



\bibitem[H]{H} Hartshorne, R.: \textit{Residues and Duality.} Lecture
Notes in Math., \textbf{20}. Springer-Verlag, Berlin-New York, 1966.

\bibitem[ILN]{ILN} Iyengar, S.B.; Lipman, J.; Neeman, A.: Relation between two twisted inverse image pseudofunctors in duality theory. \textit{ Compositio Mathematica} \textbf{151} (2015), no. 4, pp. 735--764.


\bibitem[K]{Kh} Khusyairi, M. H.:
\textit{Grothendieck Duality For Flat Morphisms}, Ph. D. thesis, Australian National University, 2017.
\url{https://openresearch-repository.anu.edu.au/server/api/core/bitstreams/a4e5ec86-c79d-42c4-ad39-2ec364783c6b/content}


\bibitem[L]{yellow}  Lipman, J.: Notes on derived categories and Grothendieck Duality, in \textit{Foundations of Grothendieck duality for diagrams of schemes,} pp. 1--259, Lecture Notes in Math. {\bf 1960}, Springer-Verlag, Berlin-New York, 2009.

\bibitem[Na]{nag} Nagata, M.:
A generalization of the imbedding problem of an abstract variety in a complete variety.
\textit{J. Math. Kyoto Univ.} \textbf{3} (1963), pp. 89--102.

\bibitem[Ny]{nay} Nayak, S.:
Pasting pseudofunctors in \textit{Variance and duality for Cousin complexes on formal schemes}, pp. 195--271, \textit{Contemp. Math.}, \textbf{375}, 
American Mathematical Society, Providence, RI, 2005

\bibitem[Ne]{Nct} Neeman, A.: The chromatic tower for $D(R)$. {\it Topology}\/ {\bf 31} (1992), no.~3, 519--532.

\bibitem[S]{S1} Shaul, L.: The twisted inverse image pseudofunctor over commutative DG rings and perfect base change. \textit{Advances in Mathematics} \textbf{320} (2017), pp. 279--328. 

\bibitem[V]{vbc} Verdier, J.-L.: 
Base change for twisted inverse image of coherent sheaves, in \textit{Algebraic Geometry}, Oxford Univ. press, 1969, pp. 393--408.

\bibitem[Y1]{Y1} Yekutieli, A.: \textit{Derived categories}. Cambridge Stud. Adv. Math. \textbf{183}, Cambridge University Press, Cambridge, 2020.

\bibitem[Y2]{Y2} Yekutieli, A.: Duality and Tilting for Commutative DG Rings. Preprint: \texttt{arXiv:1312.6411} (\url{https://arxiv.org/abs/1312.6411}).


\bibitem[YZ]{YZ} Yekutieli, A.; Zhang, J.J.: Rigid dualizing complexes over commutative rings. \textit{Algebra Represent Theory} \textbf{12} (2009) pp. 19--52.
	
\end{thebibliography}
\end{document}